\documentclass[11pt]{article}
\usepackage[T1]{fontenc}
\usepackage[utf8]{inputenc}
\usepackage{lmodern}
\usepackage[vmargin=1in, hmargin=1.16in]{geometry}
\usepackage{authblk}
\usepackage{orcidlink}
\usepackage{amsthm,amsmath,amsfonts,amssymb}
\usepackage[authoryear,round]{natbib}
\usepackage{hyperref}
\hypersetup{colorlinks=true,allcolors=blue!60!black}
\usepackage{tikz}
\usetikzlibrary{positioning, arrows.meta}
\usepackage{subcaption}
\usepackage{booktabs}
\usepackage{longtable}
\usepackage{bm}
\usepackage[dvipsnames]{xcolor}

\theoremstyle{plain}
\newtheorem{theorem}{Theorem}[section]
\newtheorem{proposition}[theorem]{Proposition}
\newtheorem{lemma}[theorem]{Lemma}
\newtheorem{corollary}[theorem]{Corollary}
\theoremstyle{definition}
\newtheorem{definition}[theorem]{Definition}
\newtheorem{assumption}[theorem]{Assumption}

\newtheorem{remark}[theorem]{Remark}
\newtheorem{axiom}{Axiom}

\newcommand{\bbP}{\mathbb{P}}
\newcommand{\bbR}{\mathbb{R}}
\newcommand{\bbE}{\mathbb{E}}
\newcommand{\cL}{\mathcal{L}}
\newcommand{\cH}{\mathfrak{h}}
\newcommand{\cE}{\mathcal{E}}
\newcommand{\cZ}{\mathcal{Z}}

\newcommand{\cQ}{\mathcal{Q}}
\newcommand{\pa}{\mathrm{pa}}
\newcommand{\Pa}{\mathrm{Pa}}
\newcommand{\an}{\mathrm{an}}
\newcommand{\de}{\mathrm{desc}}
\newcommand{\An}{\operatorname{An}}
\newcommand{\De}{\mathrm{Desc}}
\newcommand{\cG}{\mathcal{G}}
\DeclareMathOperator{\Conf}{Conf}
\DeclareMathOperator{\Cov}{cov}
\DeclareMathOperator{\Var}{var}
\newcommand{\indep}{\perp\!\!\!\!\perp}

\title{Confounding bias of a statistical functional}
\author[1]{Olivier Côté\,\orcidlink{0009-0000-5632-3472}}
\author[2]{Arthur Charpentier\,\orcidlink{0000-0003-3654-6286}}
\author[1]{Marie-Pier Côté\,\orcidlink{0000-0003-0383-1689}}
\author[2]{Marouane Il Idrissi\,\orcidlink{0000-0001-6642-4752}}
\affil[1]{École d'actuariat, Université Laval}
\affil[2]{Département de mathématiques, Université du Québec à Montréal}
\date{}

\begin{document}
\maketitle

\begin{abstract}
Confounding keeps an association between exposures and an outcome from being read as a causal effect. We define the confounding bias of a statistical functional as its value under the observational law minus its value under a law in which the exposures, the variables indexed by a set $S$, are randomized. When $S$ has two or more elements, a Markovian acyclic structural causal model admits several interventional laws, which differ in how they handle the dependence within~$S$. To uniquely define the confounding bias, we must single out one law.
We state four axioms under which an interventional law severs the edges from outside $S$ into $S$ and preserves the causal mechanisms within $S$. Exactly one law, the edgewise interventional law, satisfies them. 
Taking this law as the reference, we propose a canonical definition for the confounding bias of a statistical functional defined under the observational and edgewise interventional laws, and we allocate it among the exposures along the topological order. Finally, we show that the observational law and the causal graph identify the edgewise interventional law if and only if a positivity condition holds, and we write the confounding bias of a conditional expectation as a normalized\linebreak conditional covariance.
\end{abstract}


\noindent\textbf{Correspondence:} \href{mailto:olivier.cote.12@ulaval.ca}{olivier.cote.12@ulaval.ca}

\section{Introduction}
\label{sec:intro}

Since 1950, several observational studies reported an association between smoking and lung cancer, and many statisticians objected that the groups compared were not randomized \citep{Parascandola:2004}. Among them, \citet{Fisher:1958lung} argued %
that smoking and lung cancer ``might be largely influenced by a common cause, in this case the individual genotype'', without any direct causation between them.
\citet{Cornfield/al:1959} replied that the observed risk ratio of nine could be entirely spurious, that is, equal to one had smoking been randomly assigned, only if the association between a common cause and smoking was at least as strong as nine. 
We understand this discussion as a comparison of the same risk ratio with smoking as observed and as randomly assigned.

The same comparison has been rebuilt one class of statistical functionals at a time: for differences of proportions under an unobserved binary confounder \citep{Rosenbaum/Rubin:1983sens}, for risk ratios \citep{Ding/VanderWeele:2016},  for regression coefficients through the omitted-variable bias formula \citep{Cinelli/Hazlett:2020}, and for conditional treatment effects through the confounding function \citep{Yang/al:2025}.
Other works cover several functionals at once, contrasts between exposure levels on three scales in \citet{VanderWeele/Arah:2011} and linear functionals of the outcome regression in \citet{Chernozhukov/al:2026}.
More generally, \citet{Greenland/al:1999} note  
that confounding  can be measured by the association parameter minus the causal parameter.

Every comparison above is in fact the same subtraction:
a statistical functional under the observational law, minus the same functional under an interventional law, a hypothetical law that leaves no room for confounding. In this paper, we call this difference the confounding bias of the functional and we define it for every statistical functional defined at both laws, the largest class for which the subtraction makes sense. We use the word \emph{bias} in its established statistical sense, where a bias is what a procedure delivers under the law that generates the data, minus what it is meant to deliver \citep[][\S1.1]{Lehmann/Casella:1998}. Here, the target is the statistical functional under the interventional law, under which the exposures (e.g., smoking) behave as if they were randomized. Our motivation comes from proxy effects in insurance pricing \citep{Cote/al:2026_ARSIA}, a kind of unfair price differentiation conceptually linked to confounding bias. Their characterization requires a formal definition of this bias.

We write $\mathbf Z=(Z_1,\ldots,Z_p)$ for the observed variables, indexed by $[p]:=\{1,\ldots,p\}$, and~$\bbP$ for their law. Each variable takes its values in a standard Borel space, so that discrete, continuous and mixed variables are covered. The law $\bbP$ alone does not determine the interventional law, which depends on which variables cause which. We therefore work in a Markovian acyclic structural causal model \citep{Pearl:2009}, in which each $Z_j$ is generated by a structural equation from its parents and from its own exogenous noise (\S\ref{sec:setup}).  The parents define a directed acyclic graph, the causal graph~$\cG$ of the model, with an edge from each parent into its child. A coalition~$S \subseteq [p]$ indexes a subset of variables whose effects on other variables we aim to study, and on which randomization is desired. The sub-vector is~$\mathbf Z_S := (Z_j)_{j \in S}$. The complement~$\overline S := [p] \setminus S$ indexes all other variables. We borrow ``coalition'' from game theory.

When $S$ is not a singleton, several options of interventional laws leave no room for confounding, and they differ in the dependence they keep within~$S$.  
Most existing interventions on~$S$ either also sever the edges within~$S$, or leave to the analyst the choice of what replaces the severed inputs.
The operator~$\mathrm{do}(\mathbf Z_S=\mathbf z_S)$ of \citet{Pearl:1995} severs every edge into~$S$, including those within~$S$. Soft and stochastic interventions \citep{Eberhardt/Scheines:2007, Munoz/vanderLaan:2012, Correa/Bareinboim:2020}, mediation regimes \citep{Didelez/al:2006} and edge interventions \citep{Shpitser/Tchetgen:2016} leave to the analyst the choice of a replacement, a distribution for an intervened mechanism or a constant for a severed edge. \citet{Sadeghi/Soo:2025} axiomatize families of interventional laws for interventions on a single variable. \citet{Park/al:2023} axiomatize causality in measure-theoretic terms, a promising direction that we pursue in this paper. For a non-singleton~$S$, no interventional law stands out as canonical, so the confounding bias of a statistical functional is not uniquely defined. The ambiguity matters most for functionals that are sensitive to the dependence within~$S$, such as the mediation effects of \citet{Vansteelandt/Daniel:2017}.%

To produce the desired randomization, we state four axioms under which an intervention on the coalition $S$ severs the causal relationships from $\overline S$ to $S$ and leaves every other causal relationship unchanged.
Going further would have three costs. First, any additional change would make its way into the confounding bias, which would then not measure confounding alone. Second, effects among exposures depend on the mechanisms inside~$S$, and replacing them would make our definition unusable for mediation effects. Third, each further departure from $\bbP$ could complexify identification. 

\newpage 
We prove three groups of results.

First, we demonstrate (Theorem~\ref{theo:ghost-law-unique}) that, for every coalition~\mbox{$S \subseteq [p]$}, the structural causal model determines exactly one law that satisfies the four axioms of Definition~\ref{def:ghosting-axioms}: preservation, retrofitting, exogeneity and calibration. We call it the edgewise interventional law and show that it is the law of a random vector~$\mathbf Z^{\mathrm{do}(S)}$ in which each variable of the coalition 
takes, in place of its parents outside~$S$, its own independent replica of its ancestors
(Proposition~\ref{prop:ghost-representation}). Exchangeability, in its classical sense in causal inference \citep[Chap.~2]{Hernan/Robins:2020}, holds by construction for this random vector (Proposition~\ref{prop:po-exchangeability}). The conditional law of~$\mathbf Z^{\mathrm{do}(S)}_{\overline S}$ given~$\mathbf Z^{\mathrm{do}(S)}_S=\mathbf z_S$ is the hard-intervention law of \citet{Pearl:2009} for almost every~$\mathbf z_S$ under the law of~$\mathbf Z^{\mathrm{do}(S)}_S$ (Corollary~\ref{cor:bridge}).

Second, for a coalition~$S$, confounding may create a discrepancy between~$\bbP$ and~a given reference interventional law~$\mathbb Q$, and confounding bias is the consequence of that discrepancy for a chosen statistical functional~$\nu$ (Definition~\ref{def:conf-bias}) defined at both laws, such as a regression coefficient, a risk ratio or a mediation contrast. 
Different interventional laws can give different confounding biases, but exactly one law satisfies Axioms~\ref{ax:preservation} to~\ref{ax:calibration} (Theorem~\ref{theo:ghost-law-unique}). Taking this law as the reference gives a canonical definition of the confounding bias for every coalition of exposures and every statistical functional, a range that, to our knowledge, subsumes those of earlier formal definitions.
Every functional has zero confounding bias exactly when the intervention leaves the law of~$\mathbf Z$ unchanged (Proposition~\ref{theo:unconf-null}). Intervening on the members of $S$ one at a time, we split the confounding bias into the telescoping sum~\eqref{eq:telescoping} and characterize its null steps (Corollary~\ref{cor:telescoping-conf}).

Third, we state positivity as an absolute continuity condition between laws (Assumption~\ref{ass:positivity}). We show that the observational law and the causal graph determine the edgewise interventional law if and only if positivity holds (Proposition~\ref{prop:identification}).
When the edgewise interventional law has a density with respect to the observational law, we write the confounding bias of a conditional expectation as a normalized conditional covariance with this density (Proposition~\ref{prop:conf-density}). This confounding bias vanishes when we condition on the coalition and its parents, and it is identified whenever the density is. Throughout, we illustrate the results with our linear-Gaussian running example, for which we compute in closed form the confounding bias of three functionals, among them an interventional indirect-effect functional.

The remainder of the paper is organized as follows. In \S\ref{sec:scm}, we define the Markovian acyclic structural causal model, its graph and its structural kernels. In \S\ref{sec:why-edge-cut}, we state and motivate the four axioms, prove that exactly one law satisfies them, and introduce a linear-Gaussian running example. In \S\ref{sec:ghost-representation}, we represent the characterized law stochastically with independent replicas and relate it to potential outcomes and to hard intervention. 
In \S\ref{sec:confounding}, we define confounding bias, allocate it among the members of the coalition, study its identification, and conclude the running example.
In~\S\ref{sec:discussion}, we discuss the scope of the assumptions and the open problems, and in the appendix, we prove the remaining results and detail the running example.

\newpage

\section{Structural causal models}
\label{sec:scm}

In this section, we present the noise and the structural mechanisms of the Markovian structural causal models of \citet{Pearl:2009}. From them, we derive the induced graph and its relations, then the observational law as a pushforward, and the structural kernels. Most of these notions are standard, and we recall them to fix the notation. Two of our choices are not standard, and we rely on them throughout. First, we split the parents of each node of the coalition into inside and outside parents (Definition~\ref{def:graph-vocabulary}). Second, we derive the structural kernels from the mechanisms, so they are defined at every parent value, even outside the support of the law of the parents (Definition~\ref{def:obs_and_kernel}).

\subsection{Primitives and induced graph}
\label{sec:setup}

To model the causal system behind $\mathbf{Z}$, we define  the exogenous independent noises~$\varepsilon_1,\ldots,\varepsilon_p$ and the structural mechanisms~$h_1,\ldots,h_p$. For each $j\in[p]$, the mechanism $h_j$ maps its noise $\varepsilon_j$ and a subset of the other variables, its inputs, to the value of $Z_j$. We assume that the system is acyclic and, without loss of generality, we index the variables in a topological order so that~$j < k$ whenever~$Z_j$ is an input of~$h_k$. We call each index $j\in[p]$ a node,\linebreak in view of the induced graph. %

\begin{definition}[Noise and structural mechanisms]
\label{def:structural-mechanisms}
Each node $j \in [p]$ indexes a variable~$Z_j$ with values in its standard Borel state space~$(\cZ_j, \mathcal B_j)$. For a set~$A\subseteq[p]$, we write $\cZ_A := \prod_{j \in A} \cZ_j$ for the product of the state spaces, with~$\cZ_\varnothing$ a one-point space, and~$\mathbf Z_A := (Z_j)_{j \in A}$ for the sub-vector, with values $\mathbf z_A \in \cZ_A$. The whole vector $\mathbf Z$ takes its values\linebreak in $(\cZ, \mathcal B) := \prod_{j=1}^p (\cZ_j, \mathcal B_j)$.
\begin{enumerate}
\item[(i)] \emph{Noise.} The noises $\varepsilon_1, \ldots, \varepsilon_p$ are mutually independent random elements, and each $\varepsilon_j$ takes values in a standard Borel space $(\cE_j, \mathcal F_j)$ and has law~$\eta_j$. The noise vector $\boldsymbol\varepsilon = (\varepsilon_1, \ldots, \varepsilon_p)$ has law $\boldsymbol{\eta} := \bigotimes_{j=1}^p \eta_j$ on $(\cE, \mathcal F) := \prod_{j=1}^p (\cE_j, \mathcal F_j)$. For $A\subseteq[p]$,\linebreak we write $\boldsymbol\varepsilon_A := (\varepsilon_j)_{j\in A}$.
\item[(ii)] \emph{Structural mechanisms and parents.} For each $j \in [p]$, let $\pa(j) \subseteq [j-1]$ denote the set of structural parents of node $j$, and let $h_j : \cZ_{\pa(j)} \times \cE_j \to \cZ_j$ be its measurable structural mechanism. The set $\pa(j)$ is minimal, in the sense that the law of $h_j(\mathbf z_{\pa(j)}, \varepsilon_j)$ depends on each coordinate of~$\mathbf z_{\pa(j)}$. Formally, there is no proper subset $A \subsetneq \pa(j)$ such that every pair of values of $\mathbf z_{\pa(j)}$ that agree on $A$ gives the same law of $h_j(\mathbf z_{\pa(j)}, \varepsilon_j)$.
\end{enumerate}
\end{definition} 

The minimality of $\pa(j)$ in Definition~\ref{def:structural-mechanisms}(ii) is a distributional analogue of the parents of \citet[Definition~2.6]{Bongers/al:2021}. We impose it at every point of $\cZ_{\pa(j)}$, so the set~$\pa(j)$ depends on the mechanism~$h_j$ and the noise law $\eta_j$. 
A structural parent~$k\in\pa(j)$ changes the law of $h_j(\mathbf z_{\pa(j)},\varepsilon_j)$ at some pair of parent values differing only in coordinate~$k$, possibly outside the support of~$\mathbf Z_{\pa(j)}$.

A directed graph consists of a set of nodes and a set of directed edges.
The induced graph~$\cG$ is the directed graph with nodes~$[p]$ and an edge~$(k,j)$ for each 
structural parent~$k$ of~$j$. We draw the edge~$(k,j)$ as an arrow from~$Z_k$ to~$Z_j$. Because $\pa(j) \subseteq [j-1]$, the graph~$\cG$ is acyclic. Distinct mechanisms and noise laws can share the graph~$\cG$, which records the arguments of each mechanism but not the mechanism itself \citep{Bongers/al:2021}.  We~define the~relations~in~$\cG$~as~follows.

\newpage 

\begin{definition}[Relations in the induced graph]
\label{def:graph-vocabulary}
In the graph $\cG$ induced by the structural mechanisms of Definition~\ref{def:structural-mechanisms}, fix a node $j \in [p]$ and a coalition $S \subseteq [p]$.
\begin{enumerate}
\item[(i)] \emph{Parents and children.} The parents of node $j$ are its structural parents $\pa(j)$ of Definition~\ref{def:structural-mechanisms}(ii), and each has an edge into $j$ in $\cG$. We call $j$ a child of each node $k \in \pa(j)$.
\item[(ii)] \emph{Ancestors and descendants.} The ancestors $\an(j)$ of node $j$ are its parents, the parents of those parents, and so on. The descendants $\de(j)$ are the nodes $k$ with $j \in \an(k)$. Because~$\cG$ is acyclic, neither set contains $j$. %
\item[(iii)] \emph{Inside and outside parents.} The inside and outside parents of node $j$ are
$$
I_j := \pa(j) \cap S, \qquad O_j := \pa(j) \cap \overline S.
$$
Thus $\pa(j)$ is the union of the disjoint sets $I_j$ and $O_j$, where the letters $I$ and $O$ stand for inside and outside, and either set may be empty. Both sets depend on~$S$, which we leave implicit in the notation because it is clear from context throughout.
\item[(iv)] \emph{Set-valued extensions.} We extend the parents, the ancestors and the descendants from a node to a set $A \subseteq [p]$ as the union over the nodes of $A$, with $A$ itself removed,
$$
\pa(A) := \bigcup_{i \in A} \pa(i) \setminus A, \quad \an(A) := \bigcup_{i \in A} \an(i) \setminus A, \quad \de(A) := \bigcup_{i \in A} \de(i) \setminus A.
$$
For notational convenience, capital letters add the set itself back, so~${\An(A):=\an(A)\cup A}$, and similarly for~$\De(A)$ and~$\Pa(A)$. The parents of~$S$ are the outside parents of its nodes, so that~$\pa(S)$ is the union of the sets~$O_j$ over~$j\in S$.
\end{enumerate}
\end{definition}

Note that all four items in Definition~\ref{def:graph-vocabulary} refer to the induced graph $\cG$ of the original mechanisms~$h_j$, even after the intervention on $S$. For $j \in S$, the inside parents $I_j$ are the parents that node $j$ keeps once the edges from $\overline S$ into $S$ are removed, so items~(i) and~(iii) together describe the graph without these edges, which we need not introduce.
We illustrate the four items of Definition~\ref{def:graph-vocabulary} in Figure~\ref{fig:graph-vocabulary} for a six-node DAG with $S=\{2,4\}$. Node $4$ has the inside parent $2$ and the outside parent $3$, while node $2$ has no inside parent, that is,~$I_2=\varnothing$. The intervention we construct in \S\ref{sec:why-edge-cut} severs the edges from $\pa(S)=\{1,3\}$ into $S$, namely~$Z_1\to Z_2$ and~$Z_3\to Z_4$, represented as dashed arrows in Figure~\ref{fig:graph-vocabulary}.

\begin{figure}
\centering
\colorlet{Sfill}{yellow!60!orange!35}
\begin{tikzpicture}[
  >=Stealth,
  V/.style={circle, draw, minimum size=6.5mm, inner sep=1pt, font=\footnotesize},
  lab/.style={anchor=west, font=\footnotesize, inner sep=0pt}]

  \begin{scope}[xshift=1.20cm]
    \draw[rounded corners, fill=Sfill, draw=black!60, semithick]
      (0.70,0.30) rectangle (3.50,1.50);
    \node[font=\footnotesize] at (2.10,1.72) {$S$};

    \node[V] (Z1) at (0,0)        {$Z_1$};
    \node[V] (Z2) at (1.40,0.90)  {$Z_2$};
    \node[V] (Z3) at (1.40,-0.90) {$Z_3$};
    \node[V] (Z4) at (2.80,0.90)  {$Z_4$};
    \node[V] (Z5) at (2.80,-0.90) {$Z_5$};
    \node[V] (Z6) at (4.20,0)     {$Z_6$};

    \draw[->, dashed] (Z1) -- (Z2);
    \draw[->]         (Z1) -- (Z3);
    \draw[double=Sfill, double distance=1pt] (Z2.east) -- (2.35,0.90);
    \draw[-{Stealth[scale=1.3]}] (2.45,0.90) -- (Z4.west);
    \draw[->, dashed] (Z3) -- (Z4);
    \draw[->]         (Z3) -- (Z5);
    \draw[->]         (Z4) -- (Z6);
    \draw[->]         (Z5) -- (Z6);
  \end{scope}

  \node[anchor=north, font=\scriptsize, inner sep=0pt] at (3.30,-1.45)
    {\begin{tabular}{@{}l@{\hspace{1.5mm}}l@{}}
      \multicolumn{2}{@{}l}{Edge:}\\[1pt]
      \tikz[baseline=-0.6ex]\draw[double, double distance=1pt] (0,0) -- (0.6,0); & within $S$, preserved by the intervention on $S$\\
      \tikz[baseline=-0.6ex]\draw (0,0) -- (0.6,0);                              & into $\overline S$, preserved by the intervention on $S$\\
      \tikz[baseline=-0.6ex]\draw[dashed] (0,0) -- (0.6,0);                      & from $\overline S$ into $S$, severed by the intervention on $S$
    \end{tabular}};

  \foreach \c in {2,4} {
    \fill[Sfill] ({11.30+0.45*(\c-1)-0.20},1.15) rectangle ({11.30+0.45*(\c-1)+0.20},-2.85);
    \draw[yellow!60!orange!75, line width=0.4pt]
      ({11.30+0.45*(\c-1)-0.20},1.15) -- ({11.30+0.45*(\c-1)-0.20},-2.85)
      ({11.30+0.45*(\c-1)+0.20},1.15) -- ({11.30+0.45*(\c-1)+0.20},-2.85);
  }

  \node[font=\footnotesize] at (12.425,1.85) {Node};
  \draw (11.10,1.64) -- (13.75,1.64);
  \node[anchor=west, font=\scriptsize, inner sep=0pt, text=black] at (7.00,1.40) {Def.~\ref{def:graph-vocabulary}};
  \foreach \c in {1,...,6}
    \node[font=\footnotesize] at ({11.30+0.45*(\c-1)},1.40) {$\c$};

  \draw              (6.90,1.15)  -- (13.80,1.15);
  \draw              (6.90,0.65)  -- (13.80,0.65);
  \draw[black!25]    (6.90,0.15)  -- (13.80,0.15);
  \draw[black!25]    (6.90,-0.85) -- (13.80,-0.85);
  \draw[black!25]    (6.90,-2.35) -- (13.80,-2.35);
  \draw              (6.90,-2.85) -- (13.80,-2.85);

  \foreach \y/\it in {0.40/(i), -0.10/(ii), -1.10/(iii), -2.60/(iv)}
    \node[lab, text=black] at (7.00,\y) {\it};

  \node[lab] at (7.95,0.90)  {Exposure coalition $S$};
  \node[lab] at (7.95,0.40)  {$\pa(4) = I_4 \cup O_4$};
  \node[lab] at (7.95,-0.10) {$\an(4)$};
  \node[lab] at (7.95,-0.60) {$\de(4)$};
  \node[lab] at (7.95,-1.10) {$I_4$};
  \node[lab] at (7.95,-1.60) {$O_4$};
  \node[lab] at (7.95,-2.10) {$O_2$};
  \node[lab] at (7.95,-2.60) {$\pa(S) = O_2 \cup O_4$};

  \foreach \y in {0.90,0.40,-0.10,-0.60,-1.10,-1.60,-2.10,-2.60}
    \foreach \c in {1,...,6}
      \draw[black!50, line width=0.3pt] ({11.30+0.45*(\c-1)-0.05},\y) -- ({11.30+0.45*(\c-1)+0.05},\y);
  \foreach \c/\y in {2/0.90, 4/0.90, 2/0.40, 3/0.40, 1/-0.10, 2/-0.10, 3/-0.10,
                     6/-0.60, 2/-1.10, 3/-1.60, 1/-2.10, 1/-2.60, 3/-2.60}
    \fill ({11.30+0.45*(\c-1)},\y) circle (1.7pt);
\end{tikzpicture}
\caption{Illustration of Definition~\ref{def:graph-vocabulary} on a directed graph with exposure coalition $S = \{2,4\}$, boxed. In the table, a dot marks that the column's node belongs to the row's set, and the shaded columns are the nodes of $S$.}
\label{fig:graph-vocabulary}
\end{figure}

Together, the noises and the structural mechanisms of Definition~\ref{def:structural-mechanisms} determine the variables, through the map that we now define.

\begin{definition}[Structural causal model]
\label{def:SCM}
A \emph{Markovian acyclic structural causal model} (SCM) is the pair $(\{h_j\}_{j \in [p]}, \boldsymbol{\eta})$ formed by the structural mechanisms and the noise law (with~$\varepsilon_j\sim\eta_j$) of Definition~\ref{def:structural-mechanisms}.  We define its \emph{structural map}~${\cH:\cE\to\cZ}$, with components~$\cH_j:\cE_{\An(j)}\to\cZ_j$ for~$j\in[p]$, by~${\cH_1(\varepsilon_1)=h_1(\varepsilon_1)}$ and, recursively for~${j=2,\ldots,p}$,~by
$$
\cH_j(\boldsymbol\varepsilon_{\An(j)}) := h_j\Bigl(\bigl(\cH_k(\boldsymbol\varepsilon_{\An(k)})\bigr)_{k \in \pa(j)}, \varepsilon_j\Bigr).
$$
The SCM forms the random vector $\mathbf Z := \cH(\boldsymbol\varepsilon)$, so that $Z_j = h_j(\mathbf Z_{\pa(j)}, \varepsilon_j)$ for each $j \in [p]$.
\end{definition}

Throughout, we assume that an SCM generates the observed variables. The SCM is \emph{Markovian} because its noises are mutually independent and each noise $\varepsilon_j$ is an argument of~$h_j$ and of no $h_k$ with~$k \neq j$.
The SCM is \emph{acyclic} because~$\pa(j) \subseteq [j-1]$. Without acyclicity, the structural equations must be solved simultaneously, and the law of $\mathbf Z$ may not exist or may not be unique \citep{Bongers/al:2021}. All randomness enters through the noise, because~$\mathbf Z = \cH(\boldsymbol\varepsilon)$, and the structural map $\cH$ need not be injective, so distinct noise realizations may map to the same realization of~$\mathbf Z$.

\subsection{Observational law and structural kernels}
\label{sec:structural-kernels}

The SCM yields the random vector $\mathbf Z$ and carries the structural mechanisms on which interventions will act. Before turning to interventions, we introduce two byproducts of the SCM: the observational law of~$\mathbf Z$ and the structural kernels. We then factorize the observational law into the structural kernels.

We  write $T_{\#}\mathbb Q$ for the pushforward of a law~$\mathbb Q$ through a measurable map~$T$ \citep[see, e.g.,][]{Kallenberg:2021}. We write $\cL(X)$ for the law of a random element $X$, and $\cL(X| Y=y)$ for a version of its conditional law given~${Y=y}$. For a set $A \subseteq [p]$, we write $\mathcal P(\cZ_A)$ for the set of probability measures on $\cZ_A$, so that~$\mathcal P(\cZ)$ is the case $A=[p]$. We do not restrict~$\mathcal P(\cZ)$ to laws that are Markov with respect to~$\cG$. For a law $\mathbb Q \in \mathcal P(\cZ)$, we write $\mathbb Q_A$ for the marginal of $\mathbb Q$ on $\cZ_A$, and $\mathbb Q_j$ when $A=\{j\}$.

\begin{definition}[Observational law and structural kernels]
\label{def:obs_and_kernel} Fix the SCM $(\{h_j\}_{j \in [p]}, \boldsymbol{\eta})$.
\begin{enumerate}
\item[(i)] \emph{Observational law.} The observational law is the pushforward of the noise law through the structural map, $\bbP := \cH_{\#}\boldsymbol{\eta}$.
\item[(ii)] \emph{Structural kernels.} For each $j\in[p]$ and $\mathbf z_{\pa(j)} \in \cZ_{\pa(j)}$, the structural kernel of node $j$ is
$$
\kappa_j(A\mid\mathbf z_{\pa(j)}) := \eta_j\{e \in \cE_j : h_j(\mathbf z_{\pa(j)}, e) \in A\}= \bigl(h_j(\mathbf z_{\pa(j)},\cdot)_{\#}\eta_j\bigr)(A), \qquad A\in\mathcal B_j.
$$
The kernel~$\kappa_j$ is a Markov kernel from~$\cZ_{\pa(j)}$ to~$\cZ_j$, that is, each 
$\kappa_j(\cdot\mid\mathbf z_{\pa(j)})$ is a probability measure, and for each $A \in \mathcal B_j$, the map~$\mathbf z_{\pa(j)}\mapsto\kappa_j(A\mid\mathbf z_{\pa(j)})$ is measurable.
We call $\kappa_j$ \emph{structural}, %
because $h_j$ and $\eta_j$ determine it at every point of $\cZ_{\pa(j)}$, even outside the support of $\bbP_{\pa(j)}$. For a parentless node, the space~$\cZ_{\pa (j)}=\cZ_{\varnothing}$ is a one-point space.%
\end{enumerate}
\end{definition}

We build $\mathbf Z$ node by node from the structural mechanisms $\{h_j\}_{j \in [p]}$, and its law $\bbP$ node by node from the structural kernels $\{\kappa_j\}_{j \in [p]}$. Distinct mechanisms may lead to the same kernel, but the kernels keep everything the SCM implies for the observational law. They describe how the law of~$Z_j$ changes with its parents, but not how~$Z_j$ changes at each realization of~$\varepsilon_j$, a granularity that only the mechanisms carry. The observational law factorizes as
\begin{equation}
    \label{eq:factorize}
\bbP(d\mathbf z) = \prod_{j=1}^p \kappa_j(dz_j\mid\mathbf z_{\pa(j)}). 
\end{equation}
Indeed, $\mathbf Z_{[j-1]}$ is a function of $\boldsymbol\varepsilon_{[j-1]}$, hence independent of $\varepsilon_j$, and $Z_j = h_j(\mathbf Z_{\pa(j)}, \varepsilon_j)$, so the conditional law of $Z_j$ given $\mathbf Z_{[j-1]}$ is $\kappa_j(\cdot \mid \mathbf Z_{\pa(j)})$.

Under $\bbP$, the kernel $\kappa_j$ is a version of the conditional law of $Z_j$ given $\mathbf Z_{\pa(j)}$, which the joint law determines only $\bbP_{\pa(j)}$-almost everywhere. \citet{Park/al:2023} take as primitives causal kernels, each giving the law of all the variables once a set of them is intervened on. Our structural kernels are byproducts of the mechanisms and the noise law.

\section{The edgewise interventional law}
\label{sec:why-edge-cut}

So far, we have described the system behind the observational law~$\bbP$. We now turn to the construction of the interventional law of a coalition~$S$. In \S\ref{sec:ghosting-axioms}, we state four axioms on  a candidate interventional law. In \S\ref{sec:characterization}, we prove that exactly one law satisfies them, the edgewise interventional law. In~\S\ref{sec:running}, we 
introduce a linear-Gaussian example that~runs~through~the~rest~of~the~paper.

\subsection{Axioms on the one-step kernels}
\label{sec:ghosting-axioms}

Throughout this section, we fix the SCM and a coalition~$S\subseteq[p]$ indexing variables that we randomize to study their effects.
To define confounding bias for arbitrary indexed statistical functionals, we need a law~$\bbP^{\mathrm{do}(S)}$ on~$\cZ$ that severs the edges from $\overline S$ into $S$, preserves every other mechanism, and is determined by the SCM and~$S$ alone.
We state these requirements as four axioms on the one-step kernels of a candidate law~$\mathbb Q$ and on a family of mixing kernels, which we define first.

The \emph{one-step kernel} at $j$ of a candidate law $\mathbb Q\in\mathcal P(\cZ)$ is the conditional law of $Z_j$ given its predecessors in the topological order
$$
\mathbb Q(Z_j\in\cdot\mid\mathbf Z_{[j-1]}=\mathbf z_{[j-1]}),
$$
which is a Markov kernel from~$\cZ_{[j-1]}$ to $\cZ_j$. We first state the axiom at the nodes outside~$S$.

\begin{axiom}[Preservation]
\label{ax:preservation}
At every~$j\notin S$, the one-step kernel of $\mathbb Q$ at $j$ is the kernel $\kappa_j$, that is, 
the equality~${\mathbb Q(Z_j\in\cdot\mid\mathbf Z_{[j-1]})=\kappa_j(\cdot\mid\mathbf Z_{\pa(j)})}$ holds $\mathbb Q$-almost surely.
\end{axiom}

At the nodes in~$S$, we call \emph{mixing kernels} a set~$\boldsymbol\mu=\{\mu_j\}_{j\in S}$ of Markov kernels $\mu_j$  from~$\cZ_{[j-1]}$ to~$\cZ_{O_j}$. 
When $O_j=\varnothing$, the mixing kernel~$\mu_j$ charges only the single point of~$\cZ_\varnothing$.
Each of the three axioms below is a condition on a candidate law~$\mathbb Q$ and its mixing kernels~$\boldsymbol\mu$. We link the candidate law~$\mathbb Q$ to~$\boldsymbol\mu$ and to the existing structural kernels in the next axiom.

\begin{axiom}[Retrofitting]
\label{ax:retrofitting}
At every $j\in S$, the one-step kernel of $\mathbb Q$ at $j$ is %
$\kappa_j$ with its outside parents integrated against the mixing kernel~$\mu_j$, in the sense that $\mathbb Q$-almost surely
$$
\mathbb Q(Z_j\in\cdot\mid\mathbf Z_{[j-1]})=\int\kappa_j(\cdot\mid\mathbf Z_{I_j},\mathbf u)\mu_j(d\mathbf u\mid\mathbf Z_{[j-1]}).
$$
\end{axiom}

\begin{axiom}[Exogeneity]
\label{ax:exogeneity}
At every~$j\in S$, the mixing kernel~$\mu_j$ does not vary with the predecessors of~$j$, that is, the law~${\mu_j(\cdot\mid\mathbf z_{[j-1]})}$ is the same for every~${\mathbf z_{[j-1]}\in\cZ_{[j-1]}}$.
\end{axiom}

\begin{axiom}[Calibration]
\label{ax:calibration}
At every~$j\in S$, for every kernel $\kappa$ from $\mathcal{Z}_{O_j}$ to $\cZ_j$ and every Borel set~${A \subseteq \cZ_j}$, the expectation $\bbE^{\mathbb Q}\{\int \kappa(A|\mathbf{u})\mu_j(d\mathbf{u}|\mathbf{Z}_{[j - 1]})\}$ equals $\bbE\{ \kappa(A|\mathbf{Z}_{O_j})\}$. In particular, the mixing kernel preserves the marginal law of a node~$j$ that has~$\mathbf{Z}_{O_j}$ as its only input.
\end{axiom}

\begin{definition}[Axioms of structure-preserving intervention on $S$]
\label{def:ghosting-axioms}
We say that a candidate law~$\mathbb Q$ satisfies the axioms of structure-preserving edgewise intervention on~$S$ if some mixing family~$\boldsymbol\mu$ is such that $\mathbb Q$ and~$\boldsymbol\mu$ satisfy Axioms~\ref{ax:preservation} to~\ref{ax:calibration}.
\end{definition}

Due to \eqref{ax:preservation}, we preserve the structural kernel at every node outside~$S$. At a node~$j\in S$ for which~${O_j=\varnothing}$, the only law on the one-point space~$\cZ_{O_j}$ is~$\bbP_{O_j}$. Axioms \eqref{ax:exogeneity} and \eqref{ax:calibration} thus hold at~$j$ and \eqref{ax:retrofitting} gives the structural kernel~$\kappa_j(\cdot\mid\mathbf Z_{\pa(j)})$ because~$I_j=\pa(j)$. We thus preserve kernels at every node except those in $S$ with an outside parent, consistently with other frameworks \citep{Correa/Bareinboim:2020}. For atomic interventions, \citet{Bareinboim/al:2012} impose a similar requirement on observational conditional laws, which they call modularity. At a node of~$S$ with an outside parent, we keep $\kappa_j$ and the realized inside parents $\mathbf Z_{I_j}$ under \eqref{ax:retrofitting}, which is structural invariance \citep{Haavelmo:1943}, read at the edge level \citep{Shpitser/Tchetgen:2016}. The only degree of freedom is then the mixing kernel $\mu_j$, which we require to be exogenous \eqref{ax:exogeneity} and calibrated \eqref{ax:calibration}.

Under exogeneity \eqref{ax:exogeneity}, by integrating the outside parents in \eqref{ax:retrofitting} we sever the edges from~$\mathbf Z_{O_j}$ into~$Z_j$, create no new input, and leave~$\kappa_j$ as the only channel from~$\mathbf Z_{I_j}$ to~$Z_j$. Without \eqref{ax:exogeneity}, the mixing kernel $\mu_j$ could vary with three blocks of predecessors, as follows:
\begin{enumerate}
    \item If $\mu_j$ varies with $\mathbf Z_{O_j}$, it can restore $\kappa_j$ and nullify the intervention at~$j$. The Dirac kernel~$\mu_j=\delta_{O_j}$ does so, with $\delta_{O_j}(A\mid\mathbf z_{[j-1]})=1$ if $\mathbf z_{O_j}\in A$ and $0$ otherwise, for every Borel set~$A\subseteq\cZ_{O_j}$ and every~$\mathbf z_{[j-1]}\in\cZ_{[j-1]}$.
    \item If $\mu_j$ varies with $\mathbf Z_{I_j}$, it can distort the dependence of $Z_j$ on the inside parents through paths leaving $S$. The mixing kernel $\mu_j=\bbP(\mathbf Z_{O_j}\in\cdot\mid\mathbf Z_{I_j})$, for instance, yields 
    $$\mathbb Q(Z_j\in\cdot\mid\mathbf Z_{I_j})=\bbP(Z_j\in\cdot\mid\mathbf Z_{I_j}),$$ 
    so the dependence of $Z_j$ on $\mathbf Z_{I_j}$ under $\mathbb Q$ can embed confounding~or~mediation~through~$\overline S$. 
    \item If $\mu_j$ varies with another predecessor, it can add to the one-step kernel of $Z_j$ under $\mathbb Q$ an argument that is not a parent of~$j$, and thus undesirably add an edge absent from $\cG$.
\end{enumerate}

In items~1 and~2, the edges from $\mathbf Z_{O_j}$ into $Z_j$ remain implicitly active: a failed intervention. The exogeneity axiom is consistent with existing intervention frameworks: the point masses of hard interventions, the constants of \citet{Shpitser/Tchetgen:2016}, and the intervening measures of \citet{Park/al:2023} do not vary with the predecessors.

A node $j\in S$ with $I_j=\varnothing$ is to be disconnected from all its causes, which should leave the marginal law at node~$j$ equal to~$\cL(Z_j)$ and does so under \eqref{ax:retrofitting} and \eqref{ax:calibration} with~${\kappa=\kappa_j}$. The frameworks of \citet{Sadeghi/Soo:2025} and \citet{Park/al:2023} leave the marginal law of an intervened node unconstrained. 
Under \eqref{ax:exogeneity}, several mixing kernels can preserve~$\cL(Z_j)$ for~$\kappa_j$ alone, but only $\bbP_{O_j}$ satisfies \eqref{ax:calibration} for every kernel~$\kappa$. Neither \eqref{ax:exogeneity} nor \eqref{ax:calibration} implies the other.  The kernel $\delta_{{O_j}}$ is calibrated whenever the law of~$\mathbf Z_{O_j}$ under~$\mathbb Q$ is~$\bbP_{O_j}$, but varies with~$\mathbf z_{O_j}$. The product~$\bigotimes_{k\in O_j}\bbP_k$ of the marginal laws, used by \citet{Janzing/al:2013}, satisfies \eqref{ax:exogeneity} but not \eqref{ax:calibration} when the outside parents are dependent.

 The intervention on $S$ can change the law of $\mathbf Z_{O_j}$. We could instead set $\mu_j(\cdot\mid\mathbf z_{[j-1]})$ to that law after intervention at every~$\mathbf z_{[j-1]}$, which satisfies \eqref{ax:exogeneity} and need not satisfy \eqref{ax:calibration}. The observational law of~$\mathbf Z_{O_j}$ and its law after intervention coincide when no node of~$O_j$ descends from a node of~$S$ with an outside parent, because the nodes of~$O_j$ and their ancestors then keep their structural kernels by \eqref{ax:preservation}. Otherwise they can differ, and we choose the observational law of $\mathbf{Z}_{O_j}$. Under \eqref{ax:exogeneity} and \eqref{ax:calibration}, the one-step kernel at~$j$ integrates~$\kappa_j$ against the marginal~$\bbP_{O_j}$ of the observational law, so it depends on~$S$ only through the split of~$\pa(j)$ into~$I_j$ and~$O_j$. With the law after intervention as mixing kernel, this kernel would vary with other nodes of~$S$, and the marginal law of~$Z_j$ could change at a node with~$I_j=\varnothing$. 

\subsection{Characterization of the edgewise interventional law}
\label{sec:characterization}

With axioms \eqref{ax:exogeneity} and \eqref{ax:calibration}, we force $\mu_j(\cdot\mid\mathbf z_{[j-1]})$ to equal~$\bbP_{O_j}$ at every~$\mathbf z_{[j-1]}$, the joint observational law of the outside parents. In the spirit of \citet[Chap.~13]{Hernan/Robins:2020}, we standardize $\kappa_j$ against $\bbP_{O_j}$ in the following definition.

\begin{definition}[Standardized kernel]
\label{def:standardized-kernel}
For $j\in S \subseteq[p]$, the \emph{standardized kernel} at $j$ is defined for every $A\in\mathcal B_j$ and $\mathbf z_{I_j}\in\cZ_{I_j}$ by
\begin{equation}\label{eq:do_kernel}
\kappa_j^{\mathrm{do}(S)}(A\mid\mathbf z_{I_j}) := \int_{\cZ_{O_j}}\kappa_j(A\mid\mathbf z_{I_j},\mathbf u)\bbP_{O_j}(d\mathbf u).
\end{equation}
When $O_j=\varnothing$, the convention of Definition~\ref{def:obs_and_kernel} gives $\kappa_j^{\mathrm{do}(S)}=\kappa_j$. For every $\mathbf z_{I_j}\in\cZ_{I_j}$ and~$A\in\mathcal B_j$, the standardized kernel is the pushforward
$$
\kappa_j^{\mathrm{do}(S)}(A\mid\mathbf z_{I_j})
=\bigl(h_j(\mathbf z_{I_j},\cdot,\cdot)_{\#}(\bbP_{O_j}\otimes\eta_j)\bigr)(A),
$$
which is the probability that $h_j(\mathbf z_{I_j},\mathbf U,E)\in A$ for $(\mathbf U, E)\sim\bbP_{O_j} \otimes\eta_j$, with $\mathbf z_{I_j}$ fixed.
\end{definition}

The standardized kernel $\kappa_j^{\mathrm{do}(S)}$ is a Markov kernel, because it is the integral of the Markov kernel~$\kappa_j$ against the probability measure $\bbP_{O_j}$. Unlike a regular conditional distribution,~the kernel $\kappa_j^{\mathrm{do}(S)}$ is defined at every inside-parent value, not up to a null set. The standardized kernel~\eqref{eq:do_kernel} integrates against~$\bbP_{O_j}$ the factor~$\kappa_j(\cdot\mid\mathbf z_{I_j},\mathbf u)$, which represents node~$j$ in the ``edge g-formula'' of \citet{Shpitser/Tchetgen:2016} for the intervention that assigns~$\mathbf u$ to all the edges from~$O_j$ into~$j$ at once.

We now build the edgewise interventional law from the factorization \eqref{eq:factorize}. By \eqref{ax:preservation}, we keep every factor at the nodes outside~$S$. By \eqref{ax:retrofitting}--\eqref{ax:calibration}, we replace~$\kappa_j$ at every node of~$S$ by~$\kappa_j^{\mathrm{do}(S)}$, which equals~$\kappa_j$ when~$O_j=\varnothing$. The resulting product is the unique probability measure on $\cZ$ that satisfies \eqref{ax:preservation}--\eqref{ax:calibration}.

\begin{theorem}[Characterization of the edgewise interventional law]
\label{theo:ghost-law-unique}
Fix the SCM and~$S\subseteq[p]$. The \emph{edgewise interventional law}
\begin{equation}\label{eq:edgewise-law}
\bbP^{\mathrm{do}(S)}(d\mathbf z) := \prod_{j\in S}\kappa_j^{\mathrm{do}(S)}(dz_j\mid\mathbf z_{I_j})\prod_{i\in\overline S}\kappa_{i}(dz_{i}\mid\mathbf z_{\pa(i)}),
\end{equation}
with iterated integration from~node~$p$ innermost to node~$1$ outermost, is a probability measure on $\cZ$, and it is the only element of $\mathcal P(\cZ)$ that satisfies the axioms 
of Definition~\ref{def:ghosting-axioms}.
\end{theorem}

\begin{proof}[Proof sketch] 
The factors of \eqref{eq:edgewise-law} are Markov kernels, so their iterated integral is a probability measure, and it satisfies \eqref{ax:preservation} to \eqref{ax:calibration} with the mixing kernel $\bbP_{O_j}$. Thus, a law that satisfies the axioms exists. Conversely, let $\mathbb Q$ satisfy the axioms. At a node $j\in S$ with $O_j\neq\varnothing$, the law~$\mu_j(\cdot\mid\mathbf z_{[j-1]})$ does not depend on~$\mathbf z_{[j-1]}$ by \eqref{ax:exogeneity}, this law is $\bbP_{O_j}$ by \eqref{ax:calibration}, and \eqref{ax:retrofitting} then gives the standardized kernel~\eqref{eq:do_kernel}. At every other node, \eqref{ax:preservation} or \eqref{ax:retrofitting} gives~$\kappa_j$. The one-step kernels of $\mathbb Q$ thus agree almost surely with the factors of~\eqref{eq:edgewise-law}, and induction along the topological order gives $\mathbb Q=\bbP^{\mathrm{do}(S)}$, proving unicity. 
\end{proof}

Theorem~\ref{theo:ghost-law-unique} determines $\bbP^{\mathrm{do}(S)}$ from the SCM and~$S$ alone, leaving no user-defined input. We do not require absolute continuity, because the structural kernels are defined pointwise and are thus unambiguous even outside the support of $\mathbf Z$. In \S\ref{sec:testable}, we discuss the absolute continuity requirements when only $\bbP$ is available. So far, we have defined $\bbP^{\mathrm{do}(S)}$ through kernels alone, as a probability measure on $\cZ$. We justify the name \emph{edgewise interventional law} in \S\ref{sec:ghost-representation}, where we build from the structural equations a random vector with law $\bbP^{\mathrm{do}(S)}$.

\subsection{A linear-Gaussian running example}
\label{sec:running}

Consider $\mathbf Z=(Z_1,Z_2,Z_3)$ generated from independent standard Gaussian noises~$\varepsilon_1,\varepsilon_2,\varepsilon_3$, with structural equations~\eqref{eq:toy_scm_eq} and structural map~\eqref{eq:toy_scm_map} as follows:
\begin{subequations}
\label{eq:toy_scm}
\begin{align}
\begin{bmatrix} Z_1 \\ Z_2 \\ Z_3 \end{bmatrix}
&= \begin{bmatrix} h_1(\varepsilon_1) \\ h_2(Z_1, \varepsilon_2) \\ h_3(Z_1, Z_2, \varepsilon_3) \end{bmatrix}
= \begin{bmatrix} \varepsilon_1 \\ a Z_1+\varepsilon_2 \\ b Z_2+c Z_1+\varepsilon_3 \end{bmatrix},
\label{eq:toy_scm_eq}\\
\begin{bmatrix} Z_1 \\ Z_2 \\ Z_3 \end{bmatrix}
&= \begin{bmatrix} \cH_1(\varepsilon_1) \\ \cH_2(\varepsilon_1, \varepsilon_2) \\ \cH_3(\varepsilon_1,\varepsilon_2, \varepsilon_3) \end{bmatrix}
= \begin{bmatrix} \varepsilon_1 \\ a \varepsilon_1 +\varepsilon_2 \\ (c + ab) \varepsilon_1 + b \varepsilon_2 +\varepsilon_3 \end{bmatrix} = \mathbf H \boldsymbol\varepsilon,
\label{eq:toy_scm_map}
\end{align}
\end{subequations}
where $\mathbf H$ is the lower-triangular matrix of the coefficients of $\boldsymbol{\varepsilon}$ in the last vector. The coefficients~${a, b, c \in \bbR}$ are fixed. When all three are nonzero, the induced graph has the  edges~${Z_2 \leftarrow  Z_1\to Z_3}$ and ${Z_2\to Z_3}$.  We write $N(\mathbf m,\boldsymbol\Sigma)$ for the multivariate Gaussian probability measure with mean $\mathbf m$ and covariance matrix $\boldsymbol\Sigma$. The structural kernel of the parentless node~$1$ is $\kappa_1=N(0,1)$, and for every Borel set $A\subseteq\bbR$ and all $z_1,z_2\in\bbR$ the other two are
$$
\kappa_2(A\mid z_1)=N(az_1,1)(A),\qquad \kappa_3(A\mid z_1,z_2)=N(bz_2+cz_1,1)(A).
$$
The observational law is $\bbP=\cH_{\#}\boldsymbol{\eta}=N(\mathbf 0,\mathbf H\mathbf H^{\top})$.

We intervene on the coalition~${S=\{2,3\}}$, so that~${I_3=\{2\}}$ and~${O_2=O_3=\{1\}}$. For every Borel set~${A\subseteq\bbR}$ and every~${z_2\in\bbR}$, Eq.~\eqref{eq:do_kernel} gives the standardized kernels
$$
\kappa_2^{\mathrm{do}(S)}(A)=N(0,1+a^2)(A),\qquad \kappa_3^{\mathrm{do}(S)}(A\mid z_2)=N(bz_2,1+c^2)(A),
$$
which are the laws of~$aZ_1+\varepsilon_2$ and of~$bz_2+cZ_1+\varepsilon_3$ with~$z_2$ fixed. The argument~$z_1$ of the kernels~$\kappa_2$ and~$\kappa_3$ disappears from the standardized kernels, while the structural kernel~$\kappa_1$ of node~$1$, outside the coalition, is preserved. The edgewise interventional law~\eqref{eq:edgewise-law} is thus
$$
\bbP^{\mathrm{do}(S)}(d\mathbf z)=\kappa_1(dz_1) \ \kappa_2^{\mathrm{do}(S)}(dz_2)\ \kappa_3^{\mathrm{do}(S)}(dz_3\mid z_2),
$$
so, as required, the variable $Z_1$ is independent of $(Z_2,Z_3)$ under~$\bbP^{\mathrm{do}(S)}$.

The equality~${\bbP^{\mathrm{do}(S)}=\bbP}$ holds exactly when~${a=c=0}$, whatever~$b$, that is, when no edge enters $S$ from~$\overline S$. Under~$\bbP$, the covariances of $Z_1$ with $Z_2$ and with $Z_3$ are $a$ and~${ab+c}$ by~\eqref{eq:toy_scm_map}, and both vanish only when~${a=c=0}$. Conversely, when~${a=c=0}$, the structural kernels $\kappa_2$ and $\kappa_3$ do not depend on~$z_1$ and equal the standardized kernels~$\kappa_2^{\mathrm{do}(S)}$ and~$\kappa_3^{\mathrm{do}(S)}$, so the products~\eqref{eq:factorize} and~\eqref{eq:edgewise-law} have the same factors. 

For the coalition~$\{2,3\}$, each node has the single outside parent~$1$, so our construction and the product of marginal laws of \citet{Janzing/al:2013} give the same interventional law. 
For~${S=\{3\}}$ 
both parents of node~$3$ lie outside~$S$ and are dependent through the edge~$Z_1\to Z_2$, with~$\Cov(Z_1,Z_2)=a$. Integrating~$\kappa_3$ against the joint law of~$(Z_1,Z_2)$, we obtain~${\kappa_3^{\mathrm{do}(\{3\})}=N(0,v)}$ with~$v:=1+c^2+b^2(1+a^2)+2abc$, which is the observational law of~$Z_3$ as calibration \eqref{ax:calibration} implies. Integrating~$\kappa_3$ against~$\bbP_1\otimes\bbP_2$ instead gives the 
law~$N(0,v-2abc)$,
which differs from the observational law of~$Z_3$ whenever~$abc\neq0$. %

\section{Stochastic representations}
\label{sec:ghost-representation}

We construct a random vector $\mathbf Z^{\mathrm{do}(S)}$ by replacing, in the equation of each intervened node~${j\in S}$, the input~$\mathbf Z_{O_j}$ with that of an independent replica of its ancestral subsystem. We show that the law of this vector is~$\bbP^{\mathrm{do}(S)}$, so that the edgewise interventional law has a stochastic representation as well as the kernel form (Proposition~\ref{prop:ghost-representation}). In \S\ref{sec:example}, we define three alternative random vectors and compare the three resulting laws on the linear-Gaussian running example of \S\ref{sec:running}. In \S\ref{sec:properties}, we use the coupling of~$\mathbf Z^{\mathrm{do}(S)}$ with~$\mathbf Z$ to show that the randomized coalition~$\mathbf Z^{\mathrm{do}(S)}_S$ is independent of the potential outcomes.

\subsection{Replicas and the edgewise interventional random vector}
\label{sec:replicas}

In a randomized study, experimenters inject external randomness into the system so that the variables~$(Z_j^{\mathrm{do}(S)})_{j\in S}$ are not affected by their outside parents. We model these randomization efforts by independent copies of the exogenous noise on an enlarged product space, one copy of the ancestral noises of $j$ for each $j\in S$. The observational vector~$\mathbf Z=\cH(\boldsymbol\varepsilon)$ remains a function of $\boldsymbol\varepsilon$ alone, because no randomization effort reaches it.

\begin{definition}[Ancestral noise copies and replicas]
\label{ass:ghost-noise}
\label{def:anc-ghost}
For each exposure $j\in S$, let~${\tilde{\boldsymbol\varepsilon}^{(j)} = (\tilde\varepsilon^{(j)}_{k})_{k \in \an(j)}}$ be \emph{ancestral noise copies} with law $\boldsymbol{\eta}_{\an (j)} = \bigotimes_{k \in \an(j)} \eta_k$ on a product extension of the probability space carrying the noise $\boldsymbol\varepsilon$, with law $\boldsymbol{\eta}$ as defined in \S\ref{sec:setup}. The noise~$\boldsymbol\varepsilon$ and the copies~$\tilde{\boldsymbol\varepsilon}^{(j)}$, one for each~${j\in S}$, are mutually independent.
We define the \emph{ancestral replica}
$\tilde{\mathbf Z}^{(j)} := (\tilde Z_i^{(j)})_{i \in \an(j)}$
recursively over $i \in \an(j)$~by
$$
\tilde Z_i^{(j)} := h_i\bigl(\tilde{\mathbf Z}^{(j)}_{\pa(i)}, \tilde\varepsilon_i^{(j)}\bigr) = \cH_i\bigl(\tilde{\boldsymbol\varepsilon}^{(j)}_{\An(i)}\bigr){.}
$$
\end{definition}

The copy $\tilde{\boldsymbol\varepsilon}^{(j)}$ and the noise $\boldsymbol\varepsilon_{\an(j)}$ are independent with the same law. The replica $\tilde{\mathbf Z}^{(j)}$ and the sub-vector $\mathbf Z_{\an(j)}$ of the ancestors of~$j$ are their images under the same maps~$(\cH_i)_{i\in\an(j)}$, so they are also independent with the same law.

We now rewire the structural equations to define the edgewise interventional random vector. At each intervened node $j \in S$, we unplug the outside parents of $j$ and plug in those from the replica $\tilde{\mathbf Z}^{(j)}$, while the inside parents remain connected. We leave every other equation unchanged. Because we build the replicas independently for every intervened node, all paths between two nodes of $S$ that exit and re-enter~$S$ are broken at their re-entry points. 

\begin{definition}[Edgewise interventional random vector]\label{def:edgewise-ghost-law}
The \emph{edgewise interventional random vector}~$\mathbf Z^{\mathrm{do}(S)} = (Z_j^{\mathrm{do}(S)})_{j \in [p]}$ is defined recursively along the topological order by
$$
Z_j^{\mathrm{do}(S)} :=
\begin{cases}
h_j\bigl(\mathbf Z^{\mathrm{do}(S)}_{I_j}, \tilde{\mathbf Z}^{(j)}_{O_j}, \varepsilon_j\bigr), & j \in S, \\[3pt]
h_j\bigl(\mathbf Z^{\mathrm{do}(S)}_{\pa(j)}, \varepsilon_j\bigr), & j \in \overline S.
\end{cases}
$$
With~$\cE_{\an(j)}$ the product of the~$\cE_i$ over~${i\in\an(j)}$, the recursion defines a measurable map
$$
\cH^{\mathrm{do}(S)} : \cE \times \prod_{j \in S} \cE_{\an(j)} \rightarrow \cZ, \qquad (\boldsymbol\varepsilon, (\tilde{\boldsymbol\varepsilon}^{(j)})_{j \in S}) \mapsto \mathbf Z^{\mathrm{do}(S)}.
$$
\end{definition}

Each mechanism is a map $h_j:\cZ_{\pa(j)}\times\cE_j\to\cZ_j$. The parent space of an intervened node~$j\in S$ splits as $\cZ_{\pa(j)}=\cZ_{I_j}\times\cZ_{O_j}$, after reordering the arguments of $h_j$ if needed. In Definition~\ref{def:edgewise-ghost-law}, we keep every $h_j$ but, at each intervened node, move the outside-parent coordinates from the input to the noise, and read $h_j$ as a map on~$\cZ_{I_j}\times(\cZ_{O_j}\times\cE_j)$, with endogenous input $\mathbf Z^{\mathrm{do}(S)}_{I_j}$ and enlarged noise~$\varepsilon^\star_j=(\tilde{\mathbf Z}^{(j)}_{O_j},\varepsilon_j)$. This enlarged noise is independent of all other noises. The vector $\mathbf Z^{\mathrm{do}(S)}$ is thus the random vector of a Markovian acyclic SCM that reuses every mechanism $h_j$, in which no mechanism of a node in $S$ takes an argument from $\overline S$. This is an intervention in the sense of \citet{Peters/al:2017}. With the enlarged noise, the set~$I_j$ need not be minimal in the sense of Definition~\ref{def:structural-mechanisms}(ii).

\begin{proposition}[Stochastic representation]
\label{prop:ghost-representation}
The edgewise random vector $\mathbf Z^{\mathrm{do}(S)}$ follows the edgewise interventional law, 
with, for every $j\in S$ and $\bbP^{\mathrm{do}(S)}$-almost surely,
$$
\bbP^{\mathrm{do}(S)}(Z_j \in \cdot\mid \mathbf{Z}_{[j-1]}) = \kappa_j^{\mathrm{do}(S)}(\cdot \mid \mathbf{Z}_{I_j}) = \int \kappa_j(\cdot \mid \mathbf{Z}_{I_j}, \mathbf{u})\bbP_{O_j}(d\mathbf{u}).
$$
\end{proposition}

\begin{proof}[Proof sketch]
At $j\in S$, we move $\tilde{\mathbf Z}^{(j)}_{O_j}$ from the input of $h_j$ into an enlarged noise~$(\tilde{\mathbf Z}^{(j)}_{O_j},\varepsilon_j)$, of law~$\bbP_{O_j}\otimes\eta_j$. Each node $j$ thus has a single noise $\varepsilon^\star_j$, the enlarged noise if~$j\in S$ and $\varepsilon_j$ otherwise. The noises of distinct nodes are independent, so $\varepsilon^\star_j$ is independent of $\mathbf Z^{\mathrm{do}(S)}_{[j-1]}$, built from earlier nodes. Pushing $\cL(\varepsilon^\star_j)$ through $h_j(\mathbf z_{I_j},\cdot)$ gives the standardized kernel~\eqref{eq:do_kernel} at $j\in S$ and $\kappa_j$ elsewhere, and multiplying these one-step kernels gives \eqref{eq:edgewise-law}.
\end{proof}

\subsection{Three alternative interventional laws and the running example}
\label{sec:example}
To understand the desirable behavior of the interventional law, we define three alternative random vectors, whose laws are the natural candidates against which the edgewise law can be compared. In general, none of these alternative laws satisfies the axioms of Definition~\ref{def:ghosting-axioms}.

\begin{definition}[Product, shared, and node interventional laws]
\label{def:node-shared-ghost}
We define the three random vectors of the items below recursively along the topological order. Node~$1$ has no parent, so the first coordinate of each vector is~$h_1(\varepsilon_1)$. At every later node~$j\in\overline S$, each vector keeps the structural equation of node~$j$, with its own parent coordinates in place of~$\mathbf Z_{\pa(j)}$. The items give the coordinate~$j$ at every~$j\in S$.

\emph{(i) Product interventional law.} For each $j \in S$, we draw a random vector~$\mathbf U_j$ with law~$\bigotimes_{i\in O_j}\bbP_i$, the product of the marginal laws of the outside parents of~$j$. The noise~$\boldsymbol\varepsilon$ and these vectors are mutually independent. We replace the outside parents of each~$j\in S$ by~$\mathbf{U}_j$, and write~$\bbP^{\mathrm P(S)}$ for the law of the resulting vector~$\mathbf Z^{\mathrm P(S)}$. 
This random vector and induced law are those proposed by \citet{Janzing/al:2013}. %

\emph{(ii) Shared interventional law.} We take a copy $\tilde{\boldsymbol\varepsilon}^{S}\sim\boldsymbol{\eta}_{\An(\pa(S))}$
and set~$\tilde Z_k^S:=\cH_k(\tilde{\boldsymbol\varepsilon}^{S}_{\An(k)})$ for~$k\in\pa(S)$. We replace the outside parents of every $j\in S$ by this shared replica, and write~$\cH^{\mathrm G(S)}$ for the induced map and $\bbP^{\mathrm G(S)}:=\cH^{\mathrm G(S)}_{\#}(\boldsymbol{\eta}\otimes\boldsymbol{\eta}_{\An(\pa(S))})$ for its~law.

\emph{(iii) Node interventional law.} We replace every parent of each $j\in S$ by replicas $\tilde{\mathbf Z}^{(j)}_{\pa(j)}$, and write~$\cH^{\mathrm N(S)}$ for the induced map and $\bbP^{\mathrm N(S)}:=\cH^{\mathrm N(S)}_{\#}(\boldsymbol{\eta}\otimes\bigotimes_{j\in S}\boldsymbol{\eta}_{\an(j)})$ for its~law.

At every~$j\in S$, the coordinates~$j$ of the three vectors are thus
$$
Z_j^{\mathrm P(S)}:=h_j\bigl(\mathbf Z^{\mathrm P(S)}_{I_j}, \mathbf{U}_j,\varepsilon_j\bigr),\quad
Z_j^{\mathrm G(S)}:=h_j\bigl(\mathbf Z^{\mathrm G(S)}_{I_j},\tilde{\mathbf Z}^{S}_{O_j},\varepsilon_j\bigr),\quad
Z_j^{\mathrm N(S)}:=h_j\bigl(\tilde{\mathbf Z}^{(j)}_{\pa(j)},\varepsilon_j\bigr).
$$
\end{definition}

The edgewise, product, shared, and node interventional laws, together with the observational law, differ in the one-step kernel at intervened nodes. The observational law leaves structural kernels untouched, which corresponds in \eqref{ax:retrofitting} to the Dirac kernel~$\mu_j=\delta_{O_j}$ and fails \eqref{ax:exogeneity} because it varies with the outside parents. Product intervention draws the outside parents of~$j$ independently, each from its marginal law. Its mixing kernel~$\bigotimes_{i\in O_j}\bbP_i$ does not vary with the predecessors of~$j$, but it differs from~$\bbP_{O_j}$ when these outside parents are dependent, and it then fails \eqref{ax:calibration}. The product and edgewise laws coincide when each node of~$S$ has at most one outside parent. Shared intervention draws the outside-parent blocks of all intervened nodes from a single replica. It severs exactly the edges from $\overline S$ into $S$, but its mixing kernel can depend on the values the replica has already revealed through earlier nodes of $S$, so it fails \eqref{ax:exogeneity} alone. Node intervention  also severs the edges within $S$, and violates \eqref{ax:retrofitting} in general. The three alternative laws thus fail \eqref{ax:calibration}, \eqref{ax:exogeneity} and \eqref{ax:retrofitting}, in this order.

\begin{figure}
  \centering
  \includegraphics[width=0.85\textwidth]{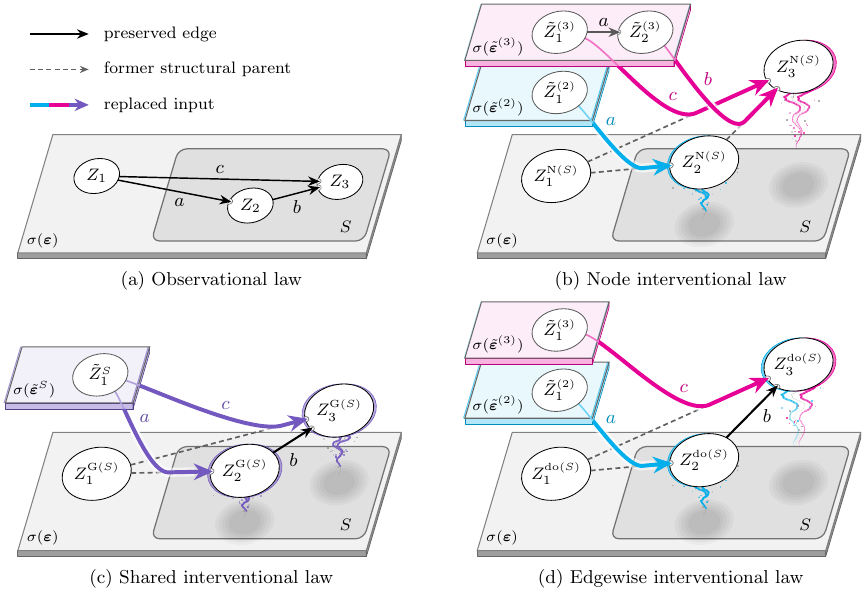}
\caption{Stochastic representations of the observational law (a) and of three interventional laws with~$S=\{2,3\}$: node (b), shared (c) and edgewise (d). Each color is a replica of the ancestral subsystem, and distinct colors are independent copies. 
}
  \label{fig:toy_example}
\end{figure}

\begin{figure}[t]
\centering
\includegraphics[width=0.85\textwidth]{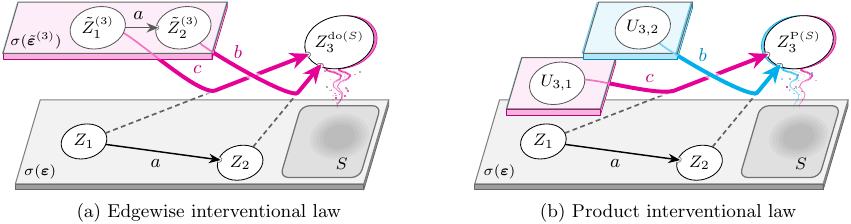}
\caption{Stochastic representations of the edgewise (a) and product (b) interventional laws with~$S=\{3\}$. In (b), the coordinates~$U_{3,1}$ and~$U_{3,2}$ of~$\mathbf U_3$ have laws~$\bbP_1$ and~$\bbP_2$. Variables on planes of distinct colors are independent.}
\label{fig:edgewise_product}
\end{figure}

We compare the four interventional laws on the SCM of \S\ref{sec:running}. We first illustrate the edgewise, shared, and node  vectors in Figure~\ref{fig:toy_example}. We then compare the edgewise and product  vectors in Figure~\ref{fig:edgewise_product}.

We keep the coalition~${S=\{2,3\}}$ of \S\ref{sec:running}, so that~${\overline S=\{1\}}$ indexes the confounder of our example, a notion that \citet{VanderWeele/Shpitser:2013} define as a pre-exposure covariate ``member of some minimally sufficient adjustment set''. We aim to study how $Z_2$ and $Z_3$ jointly influence an outcome $f(\mathbf Z)$ and how confounding bias from $Z_1$ may distort our conclusions. Here, we focus on the dependence structure of $(Z_1,Z_2,Z_3)$ under the observational law, and on how the edgewise, product, shared, and node interventional laws change it. %

An intervention must make $(Z_2, Z_3)$ independent of the confounder $Z_1$, and all four do:
$$
(Z_2^M, Z_3^M) \indep Z_1^M \quad \text{for } \ \ M \in \{\mathrm{do}(S),\mathrm{P}(S), \mathrm{G}(S), \mathrm{N}(S)\}.
$$
Yet, these interventional laws differ in the dependence within the coalition $S$. Under the observational law, the entry of $\mathbf H\mathbf H^{\top}$ for the pair $(Z_2,Z_3)$ is
$$
\Cov(Z_2, Z_3) = b(a^2+1) + ca.
$$
The causal term $b(a^2+1)=b\Var(Z_2)$ comes from the edge $Z_2\to Z_3$, and the confounding term $ca$ from the common cause $Z_1$. Each interventional law keeps or removes these terms.
\begin{itemize}
\item \emph{Edgewise interventional law} in Figure~\ref{fig:toy_example}(d). Independent replicas $\tilde Z_1^{(2)}$ and $\tilde Z_1^{(3)}$ replace $Z_1$ at the nodes $2$ and $3$, while the edge $Z_2\to Z_3$ within $S$ is preserved:
$$
\Cov\bigl(Z_2^{\mathrm{do}(S)},Z_3^{\mathrm{do}(S)}\bigr)=\Cov\bigl(Z_2^{\mathrm{do}(S)},bZ_2^{\mathrm{do}(S)}+c\tilde Z_1^{(3)}+\varepsilon_3\bigr)=b(a^2+1).
$$
The causal term survives and the confounding term $ca$ vanishes, as needed for the effect of~$Z_2$ on~$f(\mathbf Z)$ through the mediator~$Z_3$, which we revisit in \S\ref{sec:example-concluded}.
\item \emph{Product interventional law.} For~$S=\{2,3\}$, each node of~$S$ has the single outside parent~$1$, so~${\bbP^{\mathrm P(S)}=\bbP^{\mathrm{do}(S)}}$, with the same covariance.
\item \emph{Shared interventional law} in Figure~\ref{fig:toy_example}(c). A single replica $\tilde Z^S_1$ replaces $Z_1$ at both intervened nodes, so the pair $(Z_2^{\mathrm G(S)},Z_3^{\mathrm G(S)})$ has the observational law of $(Z_2,Z_3)$:
$$
\Cov\bigl(Z_2^{\mathrm G(S)},Z_3^{\mathrm G(S)}\bigr)=b(a^2+1)+ca.
$$
The observational covariance is preserved, including the confounding term $ca$.
\item \emph{Node interventional law} in Figure~\ref{fig:toy_example}(b). Node~$3$ takes replicas of both $Z_1$ and $Z_2$, hence~$Z_2^{\mathrm N(S)}$ and~$Z_3^{\mathrm N(S)}$ are functions of disjoint independent noises:
$$
\Cov\bigl(Z_2^{\mathrm N(S)},Z_3^{\mathrm N(S)}\bigr)=0.
$$
All dependence between the intervened nodes vanishes.
\end{itemize}

When~$S=\{3\}$, both parents of the node~$3$ lie outside~$S$ (Figure~\ref{fig:edgewise_product}). The variable~$Z_3$ then has the same law under the observational, node, shared and edgewise interventional laws, because the two inputs of the node~$3$ have the joint law of~$(Z_1,Z_2)$. Under~$\bbP^{\mathrm P(S)}$, however, this node instead takes independent inputs, which changes the law of $Z_3$ whenever~$abc\neq0$.

\newpage 

\subsection{Exchangeability of the randomized and observed coalitions}
\label{sec:properties}

In this subsection, we relate the interventional law to potential outcomes.
The vectors~$\mathbf Z$ and~$\mathbf Z^{\mathrm{do}(S)}$ share the noise~$\boldsymbol\varepsilon$, and their structural equations differ only at the nodes of~$S$, where the mechanisms take either the outside parents~$\mathbf Z_{O_j}$ or the replicas~$\tilde{\mathbf Z}^{(j)}_{O_j}$. The randomized coalition~$\mathbf Z^{\mathrm{do}(S)}_S$ is independent of the outside noise~$\boldsymbol\varepsilon_{\overline S}$ (Proposition~\ref{prop:Sbar-screening}i), whereas the observed coalition~$\mathbf Z_S$ is not guaranteed to be. This independence gives exchangeability in the sense of causal inference \citep[Chap.~2]{Hernan/Robins:2020}, in which the potential outcomes of Definition~\ref{def:potential-outcomes} are independent of the randomized coalition (Proposition~\ref{prop:po-exchangeability}ii). Note that this exchangeability differs from that of probability theory, where permuting the variables leaves their joint law unchanged.

At a node~${j\in S}$, the enlarged noise~$\varepsilon^\star_j$ is independent of~$\mathbf Z^{\mathrm{do}(S)}_{[j-1]}$, because the two are functions of disjoint blocks of mutually independent noises. Given its inside parents~$\mathbf Z^{\mathrm{do}(S)}_{I_j}$, the variable~$Z^{\mathrm{do}(S)}_j$ is thus independent of its other predecessors. Under~$\bbP$, the same conditional independence holds given all the parents~$\mathbf Z_{\pa(j)}$ by~\eqref{eq:factorize}, and in general not given~$\mathbf Z_{I_j}$ alone. In the running example, the variable~$Z_3$ depends on~$Z_1$ given~$Z_2$ whenever~${c\neq0}$ (\S\ref{sec:running}). %

\begin{proposition}[Independence of the coalition from the outside noise]
\label{prop:Sbar-screening}
\ 
\begin{enumerate}
\item[(i)] The randomized coalition~$\mathbf Z^{\mathrm{do}(S)}_S$ is independent of the outside noise~$\boldsymbol\varepsilon_{\overline S}$, hence of every~$\boldsymbol\varepsilon_{\overline S}$-measurable random vector.
\item[(ii)] The equality~${\mathbf Z^{\mathrm{do}(S)}_{\overline S \backslash \de(S)}=\mathbf Z_{\overline S \backslash \de(S)}}$ holds, and both sides are functions of~$\boldsymbol\varepsilon_{\overline S}$.
\end{enumerate}
\end{proposition}

\begin{proof} (i) For~${j\in S}$, Definition~\ref{def:edgewise-ghost-law} gives $ Z^{\mathrm{do}(S)}_j=h_j(\mathbf Z^{\mathrm{do}(S)}_{I_j},\tilde{\mathbf Z}^{(j)}_{O_j},\varepsilon_j),$
where~${I_j\subseteq S}$ and the replica~$\tilde{\mathbf Z}^{(j)}$ is a function of the copy~$\tilde{\boldsymbol\varepsilon}^{(j)}$. By induction along~$S$, the randomized coalition is thus a function of~$\boldsymbol\varepsilon_S$ and of the copies~$(\tilde{\boldsymbol\varepsilon}^{(i)})_{i\in S}$, which are independent of~$\boldsymbol\varepsilon_{\overline S}$ by Definitions~\ref{def:structural-mechanisms}(i) and~\ref{ass:ghost-noise}. (ii) Every ancestor of a node of~$\overline S\backslash\de(S)$ lies in~$\overline S\backslash\de(S)$, where Definitions~\ref{def:SCM} and~\ref{def:edgewise-ghost-law} give the same equations with the same noises. Both sides of~(ii) are~thus~the~same~function~of~$\boldsymbol\varepsilon_{\overline S}$.
\end{proof}

Following Proposition~\ref{prop:Sbar-screening}, the coalition is independent under $\bbP^{\mathrm{do}(S)}$ of every outside variable that is not a descendant of the coalition. We obtain this independence without conditioning on an outside variable, and no value of the coalition is fixed. We now define potential outcomes to extend 
this result
to the descendants of the coalition~$S$.

\begin{definition}[Potential outcomes]
\label{def:potential-outcomes}
Write~${\cE_{\overline S}:=\prod_{k\in\overline S}\cE_k}$. For~${\mathbf z_S \in \cZ_S}$, define the random vector of potential outcomes~$\mathbf Z_{\overline S}(\mathbf z_S)$ in~$\cZ_{\overline{S}}$ along the topological order on~$\overline S$ by 
$$
Z_k(\mathbf z_S) := h_k\bigl(\mathbf z_{I_k}, \mathbf  Z_{O_k} (\mathbf z_S), \varepsilon_k\bigr) \qquad \text{for } k \in \overline S. 
$$
Composing these mechanisms along this order gives a jointly measurable map~$\Psi:\cZ_S\times\cE_{\overline S}\to\cZ_{\overline S}$ with~${\mathbf Z_{\overline S}(\mathbf z_S)=\Psi(\mathbf z_S,\boldsymbol\varepsilon_{\overline S})}$. We write~$\cL\{\mathbf Z_{\overline S}\mid\mathrm{do}(\mathbf Z_S=\mathbf z_S)\}$ for the law of~$\mathbf Z_{\overline S}(\mathbf z_S)$, which corresponds to the hard intervention of \citet{Pearl:2009}.
\end{definition}

For each~$\mathbf z_S$, the potential outcomes~$\mathbf Z_{\overline S}(\mathbf z_S)$ are functions of~$\boldsymbol\varepsilon_{\overline S}$ alone, and are thus independent of the randomized coalition~$\mathbf Z^{\mathrm{do}(S)}_S$ by Proposition~\ref{prop:Sbar-screening}(i).
This independence is exchangeability in the form~$Y(a)\indep A$ that single-world intervention graphs display \citep{Richardson/Robins:2013}. In the next proposition, we extend it to the whole family of potential outcomes, and we show that the outside blocks~$\mathbf Z_{\overline S}$ and~$\mathbf Z^{\mathrm{do}(S)}_{\overline S}$ are both images of~$\Psi$, with the observed coalition as first argument in one and the randomized coalition in the other.

\begin{proposition}[Consistency and exchangeability of the potential outcomes]
\label{prop:po-exchangeability}
For a random vector~$\mathbf V$ in~$\cZ_S$, we write $\mathbf Z_{\overline S}(\mathbf V)$ for the potential outcomes $\Psi(\mathbf V,\boldsymbol\varepsilon_{\overline S})$.
\begin{enumerate}
\item[(i)] \emph{Consistency.} The potential outcomes satisfy~${\mathbf Z_{\overline S}(\mathbf Z_S) = \mathbf Z_{\overline S}}$ and~${\mathbf Z_{\overline S}(\mathbf Z^{\mathrm{do}(S)}_S) = \mathbf Z^{\mathrm{do}(S)}_{\overline S}}$.
\item[(ii)] \emph{Exchangeability.} The family~$\{\mathbf Z_{\overline S}(\mathbf z_S)\}_{\mathbf z_S \in \cZ_S}$ is independent of~$\mathbf Z^{\mathrm{do}(S)}_S$.
\end{enumerate}
\end{proposition}

\begin{proof}%
(i) For~${k \in \overline S}$, Definitions~\ref{def:SCM} and~\ref{def:edgewise-ghost-law} give
$$
Z_k = h_k(\mathbf Z_{\pa(k)}, \varepsilon_k)
\qquad\text{and}\qquad
Z^{\mathrm{do}(S)}_k = h_k(\mathbf Z^{\mathrm{do}(S)}_{\pa(k)}, \varepsilon_k),
$$
with the same noise~$\varepsilon_k$. Both are the recursion of Definition~\ref{def:potential-outcomes}, with~$\mathbf z_S$ replaced by~$\mathbf Z_S$ in the first and by~$\mathbf Z^{\mathrm{do}(S)}_S$ in the second, and induction on~$\overline S$ gives the two equalities. The map~$\Psi$ is jointly measurable, so both right-hand sides are random vectors. (ii) Each~$\mathbf Z_{\overline S}(\mathbf z_S)$ is~$\sigma(\boldsymbol\varepsilon_{\overline S})$-measurable, so the family generates a $\sigma$-field contained in~$\sigma(\boldsymbol\varepsilon_{\overline S})$, which is independent of~$\mathbf Z^{\mathrm{do}(S)}_S$ by Proposition~\ref{prop:Sbar-screening}(i).
\end{proof}

Consistency is thus a consequence of our construction, one of the four statuses of consistency that \citet{Pearl:2010} discusses. Exchangeability can fail for the observed coalition~$\mathbf Z_S$, because~$\mathbf Z_S$ and the potential outcomes~$\mathbf Z_{\overline S}(\mathbf z_S)$ can both depend on the noise~$\boldsymbol\varepsilon_{\an(S)}$ of the outside ancestors of~$S$. Conditioning on a suitable set of outside variables can restore exchangeability in its conditional form \citep{Hernan/Robins:2020}. In the running example with~${S=\{2,3\}}$, the potential outcome~$Z_1(\mathbf z_S)$ is~$\varepsilon_1$ for every~$\mathbf z_S$ and is not independent of the observed coalition~$(Z_2,Z_3)$ whenever~${a\neq0}$ or~${c\neq0}$.

\begin{corollary}[Conditioning on the coalition]
\label{cor:bridge}
For all Borel~${A\subseteq\cZ_S}$ and~${B\subseteq\cZ_{\overline S}}$,
$$
\bbP^{\mathrm{do}(S)}(\mathbf Z_S\in A,\mathbf Z_{\overline S}\in B)=\int_A\cL\{\mathbf Z_{\overline S}\mid\mathrm{do}(\mathbf Z_S=\mathbf z_S)\}(B)\bbP^{\mathrm{do}(S)}_S(d\mathbf z_S).
$$
Hence $\cL(\mathbf Z^{\mathrm{do}(S)}_{\overline S}\mid\mathbf Z^{\mathrm{do}(S)}_S=\mathbf z_S)=\cL\{\mathbf Z_{\overline S}\mid\mathrm{do}(\mathbf Z_S=\mathbf z_S)\}$ for $\bbP^{\mathrm{do}(S)}_S$-almost every~$\mathbf z_S$.
\end{corollary}

\begin{proof}[Proof sketch]
By Proposition~\ref{prop:po-exchangeability}(i), the coordinates outside $S$ of the edgewise  random vector are $\Psi$ evaluated at the randomized coalition and at the noise of $\overline S$. These two arguments are independent by Proposition~\ref{prop:Sbar-screening}(i), so their pair has the product law. At a fixed coalition value, only the noise remains random, and $\Psi$ gives the potential outcomes, with the hard-intervention law. Integrating over $A$ against the law of the randomized coalition gives the display, and the second claim follows by disintegration.
\end{proof}

By Corollary~\ref{cor:bridge}, the edgewise interventional law is the average of the hard interventions of \citet{Pearl:2009} on~$S$, called ``node interventions'' by \citet{Shpitser/Tchetgen:2016}, weighted by the law of the randomized coalition. 
Each of these hard interventions has the form of the truncated factorization of \citet{Pearl:2009}, which becomes the g-formula of \citet{Robins:1986} for longitudinal exposures. 
Conditioning on the coalition gives the same hard interventions under the node, shared and product interventional laws, because their equations outside~$S$ are unchanged and their randomized coalitions are independent of~$\boldsymbol\varepsilon_{\overline S}$. The four laws differ only through the law of the randomized coalition, and the edgewise law is the only one that satisfies the axioms of Definition~\ref{def:ghosting-axioms}.

By Proposition~\ref{prop:po-exchangeability}(i), we have, up to the ordering of the coordinates,
$$
\mathbf Z=\bigl(\mathbf Z_S,\Psi(\mathbf Z_S,\boldsymbol\varepsilon_{\overline S})\bigr),\qquad \mathbf Z^{\mathrm{do}(S)}=\bigl(\mathbf Z^{\mathrm{do}(S)}_S,\Psi(\mathbf Z^{\mathrm{do}(S)}_S,\boldsymbol\varepsilon_{\overline S})\bigr).
$$
The observational law~$\bbP$ and the edgewise interventional law~$\bbP^{\mathrm{do}(S)}$ thus differ only through the joint law of the two inputs of~$\Psi$: the law of the coalition and its dependence on~$\boldsymbol\varepsilon_{\overline S}$. The randomized coalition~$\mathbf Z^{\mathrm{do}(S)}_S$ is independent of~$\boldsymbol\varepsilon_{\overline S}$, and the observed coalition~$\mathbf Z_S$ need not be. 
For a coalition~$S$, confounding may make~$\bbP$ differ from~$\bbP^{\mathrm{do}(S)}$, and confounding bias is the consequence of that difference for a chosen statistical functional~$\nu$.

\section{Defining and identifying confounding bias}
\label{sec:confounding}

In this section, we define the confounding bias of a statistical functional and characterize when it vanishes. We then write the interventional law as a reweighted observational law, obtain the confounding bias of a conditional expectation as a conditional covariance, state when the observational law identifies the confounding bias, and close with the running example.

\subsection{Definition and unconfoundedness}
\label{sec:definition}

Confounding is a condition, the failure of exchangeability between observational and interventional distributions \citep{Greenland/Robins:1986, VanderWeele:2012}, and confounding \emph{bias} is the distortion that this condition introduces in a functional. The same data may show confounding bias on one scale and none on another \citep{VanderWeele:2012}. 
Confounding bias is thus a difference: a statistical functional evaluated at the observational law minus the same functional evaluated at an interventional law. We consider the class of statistical functionals that are defined at both laws and measurable in an index.

\begin{definition}[Indexed statistical functional]
\label{def:stat-functional}
Let $\cQ \subseteq \mathcal P(\cZ)$ be a collection of laws, the \emph{domain}, and let $(\xi, \mathcal B_\xi)$ be a measurable space, the \emph{index space of the functional}. The domain and the index space are part of the specification of the functional. An \emph{indexed statistical functional} is a map
$$
\nu:\cQ\times \xi\to\bbR, \qquad (\mathbb Q,a)\mapsto\nu^{\mathbb Q}(a),
$$
such that $a \mapsto \nu^{\mathbb Q}(a)$ is measurable from $(\xi, \mathcal B_{\xi})$ to $\bbR$ for each $\mathbb Q \in \cQ$. For fixed $a$, the map~$\mathbb Q\mapsto\nu^{\mathbb Q}(a)$ is a statistical functional in the sense of \citet{vonMises:1947}, and we drop the index when $\xi$ is a singleton. If $\nu^{\mathbb Q}$ is defined only up to a null set of indices, as a conditional expectation given $\mathbf Z_A$ is up to a $\mathbb Q_A$-null set, we fix one version per law~$\mathbb Q$.
\end{definition}

The index space may be a singleton, the space~$\cZ_S$, or a product for path-specific effects, and need not coincide with the coalition. We now define the confounding bias of an indexed statistical functional relative to the coalition~$S$, at a given index and interventional law.

\begin{definition}[$\mathbb Q$-confounding bias]
\label{def:conf-bias}
Fix the SCM for~$\mathbf Z$ and~$S\subseteq[p]$. Let~$\nu$ be an indexed statistical functional, with a domain containing the observational law~$\bbP$ and a specified interventional law~$\mathbb Q$ on~$\cZ$. The \emph{$\mathbb Q$-confounding bias} of~$\nu$ relative to~$S$, at~${a\in\xi}$, is
$$
\Conf_S^{\mathbb Q}(\nu;a) := \nu^{\bbP}(a) - \nu^{\mathbb Q}(a).
$$
\end{definition}

By Theorem~\ref{theo:ghost-law-unique}, exactly one law satisfies the axioms of Definition~\ref{def:ghosting-axioms}, namely the edgewise interventional law~$\bbP^{\mathrm{do}(S)}$. Therefore, when~$\mathbb Q$ is left implicit, we take~$\mathbb Q=\bbP^{\mathrm{do}(S)}$, write~$\Conf_S(\nu;a)$, and call this quantity the \emph{confounding bias} of~$\nu$ relative to~$S$. Note that the functional~$\nu$ may itself attenuate confounding, for instance by inverse probability weighting, and~$\Conf_S(\nu;a)$ then measures the remaining confounding bias.

We now show that every indexed statistical functional has zero confounding bias exactly when the intervention on $S$ leaves the observational law unchanged, as expected.

\begin{proposition}[Intervention invariance]
\label{theo:unconf-null}
Fix the SCM and~$S\subseteq[p]$. The following\linebreak are equivalent:
\begin{enumerate}
\item[(i)] Every indexed statistical functional defined at~$\bbP$ and~$\bbP^{\mathrm{do}(S)}$ has zero confounding bias. %
\item[(ii)] The edgewise interventional law~$\bbP^{\mathrm{do}(S)}$ equals the observational law~$\bbP$.
\item[(iii)] For every $j\in S$, the standardized kernel $\kappa^{\mathrm{do}(S)}_j(\cdot\mid\mathbf z_{I_j})$ is a version of the conditional law of $Z_j$ given $\mathbf Z_{\pa(j)}$ under $\bbP$.
\end{enumerate}
If~${\bbP_{I_j}\otimes\bbP_{O_j}\ll\bbP_{\pa(j)}}$ and~${Z_j\indep\mathbf Z_{O_j}\mid\mathbf Z_{I_j}}$ at every node~${j\in S}$, then (i) to (iii) hold.
\end{proposition}

\begin{proof}[Proof sketch]
Equal laws give equal functionals, so (ii) implies (i), and applying (i) to the probabilities of the Borel sets of $\cZ$ gives (ii). The factors of~\eqref{eq:factorize} and~\eqref{eq:edgewise-law} coincide outside $S$ and agree almost surely on $S$ if and only if (iii) holds, so (ii) and (iii) are equivalent by the induction in the proof of Theorem~\ref{theo:ghost-law-unique}. Under the conditional independence and the absolute continuity, the structural kernel at $j$ depends on the inside parents alone outside a set that is null for $\bbP_{\pa(j)}$ and for $\bbP_{I_j}\otimes\bbP_{O_j}$, which implies (iii). 
\end{proof}

Condition~(iii) holds trivially when no node of~$S$ has an outside parent, in particular for~${S=\varnothing}$ and~${S=[p]}$. Condition~(iii) can also hold at a node $j\in S$ with $O_j\neq\varnothing$: the minimality of Definition~\ref{def:structural-mechanisms}(ii) is imposed at every point of $\cZ_{\pa(j)}$, so the structural kernel~$\kappa_j(\cdot\mid\mathbf z_{I_j},\mathbf z_{O_j})$ may vary with $\mathbf z_{O_j}$ only on a null Borel set of $\cZ_{\pa(j)}$ for $\bbP_{\pa(j)}$ and for the product of the laws of $\mathbf Z_{I_j}$ and $\mathbf Z_{O_j}$, thus yielding condition~(iii). An empty outside-parent set $O_j$ is thus sufficient for condition~(iii) and not necessary. For a single functional, zero confounding bias is weaker than condition~(ii). We show in Remark~\ref{rem:conf-endpoints} that the absolute confounding bias is not monotone in nested coalitions.

To attribute the confounding bias of the coalition~$S$ to its nodes, we intervene on them one at a time. We list the nodes of $S$ in the topological order as~$j_1<\cdots<j_k$. For~${r=0,\ldots,k}$, we write~${S_r:=\{j_1,\ldots,j_r\}}$, with~${S_0:=\varnothing}$, and~${\mathbb Q^{(r)}:=\bbP^{\mathrm{do}(S_r)}}$. The intervention on~$S_0=\varnothing$ replaces no kernel, which gives~${\mathbb Q^{(0)}=\bbP}$, whereas~${\mathbb Q^{(k)}=\bbP^{\mathrm{do}(S)}}$ by definition. For every statistical functional $\nu$ whose domain contains~$\mathbb Q^{(0)},\ldots,\mathbb Q^{(k)}$,
we can write %
\begin{equation}\label{eq:telescoping}
\Conf_S(\nu;a)=\sum_{r=1}^k\bigl\{\nu^{\mathbb Q^{(r-1)}}(a)-\nu^{\mathbb Q^{(r)}}(a)\bigr\},
\end{equation}
for every~${a\in \xi}$. With~\eqref{eq:telescoping}, we allocate the confounding bias of~$S$ node by node. The node~$j_r$ receives the term of index~$r$ of the sum, which equals~$\Conf_{S_r}(\nu;a)-\Conf_{S_{r-1}}(\nu;a)$. Two terms can have opposite signs and offset each other. In Corollary~\ref{cor:telescoping-conf}, we characterize the nodes at which no confounding bias enters. When no outside parent of~$S$ descends from~$S$, we also show that interventions on  the nested coalitions~$S_1\subset\cdots\subset S_k$ compose, and we reduce this characterization to a conditional independence.

\newpage 

\begin{corollary}[Null steps and composition of sequential interventions]
\label{cor:telescoping-conf}
Fix the coalition $S$.
For~${r\in\{1,\ldots,k\}}$, set~${j:=j_r}$ and call step~$r$ null when~${\mathbb Q^{(r)}=\mathbb Q^{(r-1)}}$.
\begin{enumerate}
\item[(i)] Step~$r$ is null if and only if~${\kappa_{j}(\cdot\mid\mathbf z_{\pa(j)})=\kappa^{\mathrm{do}(S)}_{j}(\cdot\mid\mathbf z_{I_{j}})}$ for $\mathbb Q^{(r-1)}$-almost every~$\mathbf z_{\pa(j)}$. For every~$r'<r$, we have ${\mathbb Q^{(r)}=\mathbb Q^{(r')}}$ if and only if every step from~$r'+1$ to~$r$ is null.
\item[(ii)] If~${\pa(S)\cap\de(S)=\varnothing}$, then 
intervening on~$S_r$ in the structural equations of~$\mathbf Z^{\mathrm{do}(S_{r-1})}$ gives~$\mathbb Q^{(r)}$, and step~$r$ is null if and only if~${Z_j\indep\mathbf Z_{O_j}\mid\mathbf Z_{I_j}}$ under~$\mathbb Q^{(r-1)}$.
\end{enumerate}
\end{corollary}

\begin{proof}[Proof sketch]
For (i), the laws $\mathbb Q^{(r-1)}$ and $\mathbb Q^{(r)}$ differ only in their factor at $j$, so step~$r$ is null when these factors agree almost everywhere, and induction  gives the second claim. For (ii), no outside parent of $j$ descends from $S$, so the outside parents keep their observational law and are independent of the inside parents by Proposition~\ref{prop:Sbar-screening}, so the criterion of (i) holds if and only if~$Z_j\indep\mathbf Z_{O_j}\mid\mathbf Z_{I_j}$ under~$\mathbb Q^{(r-1)}$.
\end{proof}

Without the condition of part~(ii), a node of~$\pa(S)\cap\de(S)$ can change the law of the outside parents~$\mathbf Z_{O_j}$ under~$\mathbb Q^{(r-1)}$ away from the law~$\bbP_{O_j}$ imposed by axiom~\eqref{ax:calibration}.
The intervention on~$S_r$ of part~(ii) then standardizes~$\kappa_j$ against the shifted law and may not give~$\mathbb Q^{(r)}$. Note that the set~$\pa(S)\cap\de(S)$ can be nonempty, unlike~$\pa(j)\cap\de(j)$ for a node~$j$. 

\subsection{Confounding bias of conditional expectations}
\label{sec:conf_subclass}

If we assume that $\bbP^{\mathrm{do}(S)}\ll\bbP$, the interventional law has a Radon--Nikodym derivative with respect to the observational law and we can express the confounding bias of conditional expectations as a covariance (Proposition~\ref{prop:conf-density}). 
We first show in Proposition~\ref{prop:density} that this absolute continuity holds exactly when, at every node of~$S$, the standardized kernel is a reweighted structural kernel, and that the interventional law is then the observational law reweighted by the product of these weights.

\begin{proposition}[Interventional law as a reweighting]
\label{prop:density}
The following are equivalent:
\begin{enumerate}
\item[(i)] $\bbP^{\mathrm{do}(S)}\ll\bbP$.
\item[(ii)] For every $j\in S$, the standardized kernel $\kappa_j^{\mathrm{do}(S)}(\cdot\mid\mathbf z_{I_j})$ is absolutely continuous with respect to $\kappa_j(\cdot\mid\mathbf z_{\pa(j)})$ for $\bbP^{\mathrm{do}(S)}_{\pa(j)}$-almost every~$\mathbf z_{\pa(j)}$.
\end{enumerate}
Under these conditions, for every $j\in S$, there exists a measurable function~$w_j$ such that
$$
w_j(\mathbf z_{\Pa(j)})=\frac{d\kappa_j^{\mathrm{do}(S)}(\cdot\mid\mathbf z_{I_j})}{d\kappa_j(\cdot\mid\mathbf z_{\pa(j)})}(z_j), \qquad w_j:\cZ_{\Pa(j)}\to[0,\infty),
$$
for $\bbP^{\mathrm{do}(S)}_{\pa(j)}$-almost every~$\mathbf z_{\pa(j)}$. The product of these functions is a Radon--Nikodym derivative of~$\bbP^{\mathrm{do}(S)}$ with respect to~$\bbP$, that is,
\begin{equation}\label{eq:density}
\bbP^{\mathrm{do}(S)}(d\mathbf z)=w_S(\mathbf z_{\Pa(S)})\bbP(d\mathbf z), \qquad w_S(\mathbf z_{\Pa(S)}):=\prod_{j\in S}w_j(\mathbf z_{\Pa(j)}),
\end{equation}
where ${w_S:\cZ_{\Pa(S)}\to[0,\infty)}$ and $\Pa(S) = \pa(S) \cup S$ (Definition~\ref{def:graph-vocabulary}iv). %
With $w_j:=1$ for the nodes outside~$S$ and iterated integration in $j=1,\ldots,p$, all Borel sets $C_j \subseteq \cZ_j$ satisfy
$$
\bbP^{\mathrm{do}(S)}(C_1\times\cdots\times C_p)=\int_{C_1}\cdots\int_{C_p}\prod_{j=1}^p w_j(z_j,\mathbf z_{\pa(j)})\kappa_j(dz_j\mid\mathbf z_{\pa(j)}).
$$
\end{proposition}

\begin{proof}[Proof sketch]
Under (ii), each standardized kernel has a density $w_j$ with respect to the structural kernel, and substituting $w_j$ times the structural kernel in \eqref{eq:edgewise-law} node by node gives \eqref{eq:density} by \eqref{eq:factorize}, hence (i). Conversely, under (i), the density of the law of $(\mathbf Z_{\pa(j)},Z_j)$ divided by the density of the law of $\mathbf Z_{\pa(j)}$ gives (ii).
\end{proof}

We recall the abstract Bayes formula of \citet{Kallianpur/Striebel:1968}, see also \citet[Proposition~B.41]{Bjork:2019}, which expresses a conditional expectation under a law $\mathbb Q \ll \bbP$ through conditional expectations under $\bbP$ weighted by the Radon--Nikodym derivative. We state it in Lemma~\ref{lem:abstract-bayes} and use it to express the confounding bias of conditional expectations given a sub-vector $\mathbf Z_A$ through the Radon--Nikodym derivative of the interventional law. 

\begin{proposition}[Confounding bias of a conditional expectation]
\label{prop:conf-density}
Suppose that~$\bbP^{\mathrm{do}(S)} \ll \bbP$, let $w_S$ be the Radon--Nikodym derivative~\eqref{eq:density}, let $g$ be measurable with $g(\mathbf Z)$ integrable under both laws, fix~${A\subseteq[p]}$, and let~${\nu^{\mathbb Q}(\mathbf a):=\bbE^{\mathbb Q}\{g(\mathbf Z)\mid\mathbf Z_A=\mathbf a\}}$. For~$\bbP^{\mathrm{do}(S)}_A$-almost every~$\mathbf a$, the confounding bias is
$$
\Conf_S(\nu; \mathbf a) = \frac{-\Cov\{g(\mathbf Z), w_S(\mathbf Z_{\Pa(S)}) \mid \mathbf Z_A = \mathbf a\}}{\bbE\{w_S(\mathbf Z_{\Pa(S)}) \mid \mathbf Z_A = \mathbf a\}},
$$
where the conditional covariance and expectation are taken under~$\bbP$. The confounding bias vanishes~$\bbP^{\mathrm{do}(S)}_A$-almost everywhere when~${\Pa(S) \subseteq A}$. When~$\nu^{\bbP}(\mathbf Z_A)$ is $\bbP^{\mathrm{do}(S)}$-integrable, the average of the confounding bias against~$\bbP^{\mathrm{do}(S)}_A$ is the negative expectation of~${\Cov\{g(\mathbf Z), w_S(\mathbf Z_{\Pa(S)}) \mid \mathbf Z_A\}}$ under~$\bbP$.
\end{proposition}

\begin{proof}[Proof sketch]
By the abstract Bayes formula with the derivative $w_S$, the conditional expectation under~$\bbP^{\mathrm{do}(S)}$ is a ratio of conditional expectations under~$\bbP$, and subtracting it from $\nu^{\bbP}(\mathbf a)$ gives the covariance formula. When $\Pa(S)\subseteq A$, the derivative $w_S$ is a function of $\mathbf Z_A$, so the conditional covariance vanishes. The denominator is the density of $\bbP^{\mathrm{do}(S)}_A$ with respect to $\bbP_A$, so averaging against $\bbP^{\mathrm{do}(S)}_A$ cancels it and gives the last claim.
\end{proof}

The denominator is strictly positive for $\bbP^{\mathrm{do}(S)}_A$-almost every~$\mathbf a$, so the confounding bias is positive when the conditional covariance is negative.
This happens, for instance, when~$g(\mathbf Z)-\bbE\{g(\mathbf Z)\mid\mathbf Z_A=\mathbf a\}$ and~$w_S(\mathbf Z_{\Pa(S)})-\bbE\{w_S(\mathbf Z_{\Pa(S)})\mid\mathbf Z_A=\mathbf a\}$ tend to have opposite signs. Given~$\mathbf Z_A=\mathbf a$, the deviation of~$w_S$ is negative at the points~$\mathbf z_{\Pa(S)}$ of~$\cZ_{\Pa(S)}$ more likely under~$\bbP$ than under~$\bbP^{\mathrm{do}(S)}$.
The conditional covariance and this conditional mean are taken under~$\bbP$, so where~$w_S$ exists, identifying the confounding bias reduces to identifying~$w_S$, which we address in \S\ref{sec:testable}.

\subsection{Identification}
\label{sec:testable}

To compute the confounding bias~$\Conf_S(\nu; a)$, we evaluate $\nu$ at~$\bbP^{\mathrm{do}(S)}$, whereas we observe only independent draws from~$\bbP$. Identification from~$\bbP$ in models with hidden variables is studied, e.g., by \citet{Shpitser/Pearl:2006} and \citet{Correa/Bareinboim:2020}. We assume here that the graph $\cG$ and~$\bbP$ are known. The kernel $\kappa_j$ is then available only as a version of the conditional law of~$Z_j$ given $\mathbf Z_{\pa(j)}$ under $\bbP$, by~\eqref{eq:factorize}, and the law of the arguments of~$\kappa_j$ in~\eqref{eq:edgewise-law} may give positive probability to a $\bbP_{\pa(j)}$-null Borel set of~$\cZ_{\pa(j)}$. We make explicit the assumption required for~$\bbP$ to determine~$\kappa_j$ at these arguments.

\newpage 

\begin{assumption}[Structural positivity]
\label{ass:positivity}
Fix $S\subseteq[p]$. 
At every node~$j\in\De(S)$, the joint law of the arguments of~$\kappa_j$ in the factor at~$j$ of~$\bbP^{\mathrm{do}(S)}$ (the integrand of~\eqref{eq:do_kernel} if~$j\in S$ and~\eqref{eq:edgewise-law} otherwise) is absolutely continuous with respect to~$\bbP_{\pa(j)}$, that is,
\begin{enumerate}
\item[(i)] $\bbP^{\mathrm{do}(S)}_{I_j}\otimes\bbP_{O_j}\ll\bbP_{\pa(j)}$ for every $j\in S$, and
\item[(ii)] $\bbP^{\mathrm{do}(S)}_{\pa(j)}\ll\bbP_{\pa(j)}$ for every $j\in\de(S)$.
\end{enumerate}
\end{assumption}

For $S=\{j\}$ with $\cZ_{j}$ countable, at a child $i$ of $j$ whose other parents lie outside $\de(j)$, part~(ii) of Assumption~\ref{ass:positivity} is equivalent to~${\bbP(Z_{j}=z\mid\mathbf Z_{\pa(i)\setminus\{j\}})>0}$ almost surely for every~$z$ with~${\bbP(Z_j=z)>0}$, the positivity of \citet{Hernan/Robins:2020}. We state positivity as absolute continuity on any standard Borel space, as \citet{Dawid/Didelez:2010} do for discrete variables. Assumption~\ref{ass:positivity} excludes the structural violations of positivity of \citet{Petersen/al:2012}, which persist at every sample size,
and leaves possible their practical violations. Assumption~\ref{ass:positivity} holds in the running example for all~$(a,b,c)$.

We say that $\bbP^{\mathrm{do}(S)}$ is \emph{identifiable} if it is the same for all SCMs with~graph~$\cG$ and~\mbox{observational}~law~$\bbP$. %

\begin{proposition}[Identification of $\bbP^{\mathrm{do}(S)}$]
\label{prop:identification}
Fix the SCM and $S\subseteq[p]$.
The law $\bbP^{\mathrm{do}(S)}$ is identifiable if and only if Assumption~\ref{ass:positivity} holds.
\end{proposition}

\begin{proof}[Proof sketch]
Let $\lambda_j$ be the law of the inputs of $\kappa_j$ in \eqref{eq:edgewise-law}, which is $\bbP^{\mathrm{do}(S)}_{I_j}\otimes\bbP_{O_j}$ at~$j\in S$ and $\bbP^{\mathrm{do}(S)}_{\pa(j)}$ otherwise. For sufficiency, under Assumption~\ref{ass:positivity}, we have $\lambda_j\ll\bbP_{\pa(j)}$ at every node, so the kernels of two SCMs inducing the same $(\bbP, \cG)$ agree outside a $\bbP_{\pa(j)}$-null set, and thus agree $\lambda_j$-almost everywhere. For necessity, if $\lambda_j$ charges a $\bbP_{\pa(j)}$-null set, perturbing $\kappa_j$ on this set keeps $(\bbP, \cG)$ but changes the edgewise interventional law.
\end{proof}

By Proposition~\ref{prop:identification}, Assumption~\ref{ass:positivity} is necessary and sufficient to identify the law~$\bbP^{\mathrm{do}(S)}$, 
and it therefore suffices to identify~$\nu^{\bbP^{\mathrm{do}(S)}}$, whatever the statistical functional~$\nu$. If absolute continuity~${\bbP^{\mathrm{do}(S)}\ll\bbP}$ holds, positivity reduces to part~(i), restricted to the nodes $j \in S$ with an outside parent in $\de(S)$.  In general, neither the absolute continuity~${\bbP^{\mathrm{do}(S)}\ll\bbP}$ nor structural positivity implies the other. 

By Corollary~\ref{cor:bridge}, the edgewise interventional law averages hard interventions on~$S$, in which each node of~$S$ sends one value to all its children, so the identification under Assumption~\ref{ass:positivity} holds in the ``single world model'' \citep{Richardson/Robins:2013}. In the random vector of Definition~\ref{def:edgewise-ghost-law}, however, the nodes of~$\overline S$ receive the noise~$\boldsymbol\varepsilon_{\an(S)}$ and those of~$S$ receive independent copies of it, an intervention that \citet{Shpitser/Tchetgen:2016} call ``node inconsistent'' and show to be unidentifiable in the single world model. The edgewise interventional law is thus identifiable under the single world model, whereas its interpretation as the law of the edgewise interventional random vector requires the ``multiple worlds model'' \citep{Shpitser/Tchetgen:2016}.

\subsection{Confounding bias in the running example}
\label{sec:example-concluded}

Recall the example of \S\ref{sec:example}. We complete it with the outcome $f(\mathbf Z):=\beta_1Z_1+\beta_2Z_2+\beta_3Z_3$ and three functionals that describe how~$(Z_2,Z_3)$ act on~$f(\mathbf{Z})$. We consider the joint conditional
$$
\nu_J^{\mathbb Q}(z_2,z_3):=\bbE^{\mathbb Q}\{f(\mathbf{Z})\mid Z_2=z_2,Z_3=z_3\},
$$
the total conditional of $Z_2$
$$
\nu_{T,2}^{\mathbb Q}(z_2):=\bbE^{\mathbb Q}\{f(\mathbf{Z})\mid Z_2=z_2\},
$$
and the interventional indirect effect of \citet{Vansteelandt/Daniel:2017} for~$Z_2\to Z_3\to f(\mathbf{Z})$ taken without baseline covariates, which we define by
$$
\nu_{I,2}^{\mathbb Q}(z_2,z_2'):=\int\nu_J^{\mathbb Q}(z_2,z_3)\{d\mathbb Q(z_3\mid Z_2=z_2)-d\mathbb Q(z_3\mid Z_2=z_2')\}.
$$
The functional~$\nu_{I,2}$ departs from the effect of \citet{Vansteelandt/Daniel:2017} in the law of the mediator. Under~$\bbP^{\mathrm{do}(\{2,3\})}$, the mediator~$Z_3$ is independent of~$Z_1$ given~$Z_2$, whereas \citeauthor{Vansteelandt/Daniel:2017} draw it from its conditional law given baseline covariates, a role that~$Z_1$ could play here. To include baseline covariates, we would add them to the coalitions and condition the functional on them.

We denote the observational law by~$\mathbb Q^{(0)}:=\bbP$ and the interventional laws by~${\mathbb Q^{(1)}:=\bbP^{\mathrm{do}(\{2\})}}$ and~${\mathbb Q^{(2)}:=\bbP^{\mathrm{do}(\{2,3\})}}$. Table~\ref{tab:running-example-telescope} gives the closed forms of the three functionals under the three laws. For each functional, the target is in the row $\mathbb Q^{(2)}$, and we present in the next two rows the increments of \eqref{eq:telescoping}, the confounding bias removed by intervening on $Z_2$ and then on~$Z_3$. All the calculations are in Appendix~\ref{sec:S-running}.

\begin{table}[t]
\centering
\caption{Cumulative evaluations and telescoping confounding bias in the running example, under the observational law~$\mathbb Q^{(0)}:=\bbP$ and the interventional laws~$\mathbb Q^{(1)}:=\bbP^{\mathrm{do}(\{2\})}$ and~$\mathbb Q^{(2)}:=\bbP^{\mathrm{do}(\{2,3\})}$. The first three rows give each functional~$\nu$ under the law in the first column, the rows Step~$r$ give the increments of~\eqref{eq:telescoping}, and the bottom row gives their sum~$\Conf_{\{2,3\}}(\nu)$. Here~$\mathsf A:=(1+a^2)^{-1}$,~$\mathsf C:=(1+c^2)^{-1}$,~$\mathsf D:=(1+a^2+c^2)^{-1}$, so that~$\mathsf C-\mathsf D=a^2\mathsf C\mathsf D$.
}
\label{tab:running-example-telescope}
\renewcommand{\arraystretch}{1.6}
\newcommand{\hair}{\specialrule{0.01pt}{0pt}{0pt}}
\resizebox{\textwidth}{!}{%
\begin{tabular}{lr@{}l@{}rrr}
\toprule
& \multicolumn{3}{c}{$\nu_J^{\mathbb Q}(z_2,z_3)$} & $\nu_{T,2}^{\mathbb Q}(z_2)$ & $\nu_{I,2}^{\mathbb Q}(z_2,z_2')$\\
\cmidrule(lr){2-6}
$\mathbb Q^{(0)}$ & $\{(a-bc)\mathsf D\beta_1+\beta_2\}z_2$ & ${}+{}$ & $(c\mathsf D\beta_1+\beta_3)z_3$ & $\{a\mathsf A(\beta_1+c\beta_3)+\beta_2+b\beta_3\}z_2$ & $(b+ac\mathsf A)(c\mathsf D\beta_1+\beta_3)(z_2-z_2')$\\
$\mathbb Q^{(1)}$ & $(-bc\mathsf C\beta_1+\beta_2)z_2$ & ${}+{}$ & $(c\mathsf C\beta_1+\beta_3)z_3$ & $(\beta_2+b\beta_3)z_2$ & $b(c\mathsf C\beta_1+\beta_3)(z_2-z_2')$\\
$\mathbb Q^{(2)}$ & $\beta_2z_2$ & ${}+{}$ & $\beta_3z_3$ & $(\beta_2+b\beta_3)z_2$ & $b\beta_3(z_2-z_2')$\\
\hair
Step~1 & $a(1+abc\mathsf C)\mathsf D\beta_1z_2$ & ${}-{}$ & $a^2c\mathsf C\mathsf D\beta_1z_3$ & $a\mathsf A(\beta_1+c\beta_3)z_2$ & $ac\{(c\mathsf A-ab\mathsf C)\mathsf D\beta_1+\hphantom{a}\mathsf A\beta_3\}(z_2-z_2')$\\
Step~2 & $-bc\mathsf C\beta_1z_2$ & ${}+{}$ & $c\mathsf C\beta_1z_3$ & $0$ & $bc\mathsf C\beta_1(z_2-z_2')$\\
$\Conf_{\{2,3\}}$ & $(a-bc)\mathsf D\beta_1z_2$ & ${}+{}$ & $c\mathsf D\beta_1z_3$ & $a\mathsf A(\beta_1+c\beta_3)z_2$ & $c\{(b+ac\mathsf A)\mathsf D\beta_1+a\mathsf A\beta_3\}(z_2-z_2')$\\
\bottomrule
\end{tabular}}
\end{table}

We read Table~\ref{tab:running-example-telescope} from the last row, which gives each functional its confounding bias relative to the coalition $\{2,3\}$. For the total conditional $\nu_{T,2}$, the first step removes the entire confounding bias~${a\mathsf A(\beta_1+c\beta_3)z_2}$, and the second increment is zero. The first increment is the confounding bias relative to the coalition~$\{2\}$ and equals~$z_2$ times the omitted-variable bias that \citet{Cinelli/Hazlett:2020} bound. For the joint conditional~$\nu_J$ and the indirect functional~$\nu_{I,2}$, the second step removes the rest of the bias, which vanishes when $c=0$, that is, when $Z_1$ is not a direct cause of~$Z_3$. Every first increment %
vanishes when~$a=0$, that is, step~1 is null whenever $Z_1$ is not a cause of $Z_2$. 

The node~$1$ is not a descendant of~$2$ or~$3$, so by Corollary~\ref{cor:telescoping-conf}(ii), step~$1$ is null if and only if~$Z_2\indep Z_1$ under~$\mathbb Q^{(0)}$, that is~$a=0$, and step~$2$ if and only if~$Z_3\indep Z_1\mid Z_2$ under~$\mathbb Q^{(1)}$, that is~$c=0$. As seen in Table~\ref{tab:running-example-telescope}, the second increment of~$\nu_{T,2}$ nevertheless vanishes for every~$c$. Under~$\mathbb Q^{(1)}$, the node~$2$ receives an independent replica of~$Z_1$, so each of the pairs~$(Z_2,Z_1)$ and~$(Z_2,Z_3)$ has the same law under~$\mathbb Q^{(1)}$ as under~$\mathbb Q^{(2)}$, and because~$f$ is linear, the functional~$\nu_{T,2}$ depends only on the laws of these two pairs. Conditioning on~$Z_3$ in~$\nu_J$ and~$\nu_{I,2}$ opens the collider path~$Z_1\to Z_3\leftarrow Z_2$, and the term~$c \mathsf C \beta_1 z_3$ of~$\nu_J^{\mathbb Q^{(1)}}$ disappears only when we randomize the outside inputs of~$Z_3$. Measuring the contribution of~$Z_2$ through the mediator~$Z_3$ thus requires the coalition~$\{2,3\}$, as in the mediation literature \citep{VanderWeele/al:2014, Vansteelandt/Daniel:2017}.

A reversal of sign between two coefficients, known as the Simpson paradox \citep{Simpson:1951}, can come from a mediator or from a confounder. Under~$\mathbb Q^{(2)}$, the coefficient of~$z_2$ is~$\beta_2$ in~$\nu_J$, given the mediator~$Z_3$, and~$\beta_2+b\beta_3$ in~$\nu_{T,2}$, and the two can have opposite signs. Under~$\mathbb Q^{(0)}$, the confounder~$Z_1$ is left unadjusted, and the bias~$a\mathsf A(\beta_1+c\beta_3)$ that it adds to~$\beta_2+b\beta_3$ can also reverse its sign.

 If~$f$ had an interaction term~$Z_1Z_3$, the conditional mean of~$Z_1Z_3$ given~$Z_2=z_2$ would be~$c$ under~$\mathbb Q^{(1)}$, where~$Z_3$ receives~$Z_1$ itself, and~$0$ under~$\mathbb Q^{(2)}$, where~$Z_3$ receives an independent replica of~$Z_1$. The second increment of~$\nu_{T,2}$ would then be~$c$, and~$\nu_{T,2}^{\mathbb Q^{(1)}}(z_2)$, not~$\nu_{T,2}^{\mathbb Q^{(2)}}(z_2)$, would be the mean of~$f$ under the intervention that sets~$Z_2$ to~$z_2$. The coalition~$\{2\}$ would suffice for the total effect of~$Z_2$ \citep{Pearl:2009}, while the coalition~$\{2,3\}$ changes the estimand.

By~\eqref{eq:density} with $S = \{2, 3\}$, the Radon--Nikodym derivative of~$\mathbb Q^{(2)}$ with respect to~$\mathbb Q^{(0)}$ is
$$
w_S(\mathbf z_{\Pa(S)})=\frac{\phi(z_2;0,1+a^2)}{\phi(z_2;az_1,1)}\cdot\frac{\phi(z_3;bz_2,1+c^2)}{\phi(z_3;bz_2+cz_1,1)},
$$
where $\phi(\cdot;m,s^2)$ is the density of the Gaussian law $N(m,s^2)$. 
Under~$\mathbb Q^{(2)}$, the variable~$Z_1$ is centered and independent of~$(Z_2,Z_3)$, so the abstract Bayes formula gives~${\bbE\{Z_1w_{S}(\mathbf Z)\mid Z_2,Z_3\}=0}$. Because~the difference $f(\mathbf{Z})-\beta_1Z_1$ is a function of~$(Z_2,Z_3)$, we obtain from Proposition~\ref{prop:conf-density}
$$
\Conf_{S}(\nu_J;z_2,z_3)=-\beta_1\frac{\Cov\{Z_1,w_{S}(\mathbf Z)\mid Z_2=z_2,Z_3=z_3\}}{\bbE\{w_{S}(\mathbf Z)\mid Z_2=z_2,Z_3=z_3\}}=\beta_1\bbE(Z_1\mid Z_2=z_2,Z_3=z_3).
$$
Every law in the running example is a nondegenerate Gaussian law, so $\mathbb Q^{(2)}\ll\mathbb Q^{(0)}$ and Assumption~\ref{ass:positivity} hold for all $(a,b,c)$, and the confounding bias $\Conf_{\{2,3\}}(\nu_J)$ is identified.

Several applications share the structure of the running example. Read~$Z_1$ as ethnicity, and the edges out of~$Z_1$ as the traces that historical discrimination leaves on income~$Z_2$, place of residence~$Z_3$ and the insurance or credit outcome~$f$. The regression~$\nu_J$ of~$f$ on~$Z_2$ and~$Z_3$ leaves out~$Z_1$, because US credit regulation prohibits lenders from using protected attributes \citep{ECOA:1974}, yet it carries the confounding bias~$\Conf_{\{2,3\}}(\nu_J)$, the proxy effect of \citet{Cote/al:2026_ARSIA}. In medicine, the coefficient of a treatment~$Z_2$ in~$\nu_J$ carries confounding by indication through the disease severity~$Z_1$ \citep{Kyriacou/Lewis:2016}. Not all functionals carry the same confounding bias.

\section{Discussion}
\label{sec:discussion}

In this paper, we intervene on an arbitrary subset of the observed variables, indexed by a set~$S\subseteq[p]$ that we call a coalition. We propose a canonical definition of the confounding bias of a statistical functional~$\nu$ relative to~$S$, namely the value of~$\nu$ under the observational law~$\bbP$ minus its value under an interventional law~$\mathbb Q$ (Definition~\ref{def:conf-bias}). We take for~$\mathbb Q$ the edgewise interventional law~$\bbP^{\mathrm{do}(S)}$, which Axioms~\eqref{ax:preservation}--\eqref{ax:calibration} determine uniquely (Theorem~\ref{theo:ghost-law-unique}). Under~\eqref{ax:preservation}, we keep the structural kernel at every node outside $S$ and at every node of $S$ without outside parents. At a node of $S$ with outside parents, we keep the structural kernel and the realized inside parents under \eqref{ax:retrofitting}, and we integrate the outside parents against a fixed law under \eqref{ax:exogeneity}, which severs their edges and adds none to~$\cG$. Under~\eqref{ax:calibration}, this law is the joint observational law of~$\mathbf Z_{O_j}$, which preserves the marginal law of a node of $S$ without inside parents for every graph and every coalition. We argue that these four axioms are necessary to build an interventional law under which the coalition is randomized and the SCM is otherwise unchanged. With the edgewise interventional law, we can study both confounding and mediation effects.%

The observational law~$\bbP$ and the edgewise interventional law~$\bbP^{\mathrm{do}(S)}$ coincide exactly when every indexed statistical functional defined at both has zero confounding bias at every index (Proposition~\ref{theo:unconf-null}). We split the bias into one increment per member of~$S$ (Corollary~\ref{cor:telescoping-conf}) and, for conditional expectations, write it as a conditional covariance with~$w_S$ (Proposition~\ref{prop:conf-density}). The law~$\bbP^{\mathrm{do}(S)}$ is identifiable if and only if Assumption~\ref{ass:positivity} holds (Proposition~\ref{prop:identification}). 

Which coalition the scientific question requires is a modeling choice made before the definition applies. We prove Theorem~\ref{theo:ghost-law-unique} for a Markovian acyclic SCM with every coordinate observed. Latent confounding, cyclic systems \citep{Bongers/al:2021} and partial knowledge of~$\cG$ are beyond our scope.

Several questions remain open within our construction. Estimators of the law~$\bbP^{\mathrm{do}(S)}$ and of statistical functionals evaluated at it, and their asymptotic theory remain to be developed. Bounds on~$\Conf_S(\nu)$ under partial knowledge of the structural kernels, for instance when Assumption~\ref{ass:positivity} fails,
remain open. 
Finally, the increments of~\eqref{eq:telescoping} follow the topological order of~$S$, and an allocation of the confounding bias among the members of~$S$ that depends on no order of intervention remains to be defined.

\section*{Acknowledgments}

We thank Dan Goreac for useful discussions. This work was supported by funding from the Natural Sciences and Engineering Research Council of Canada (NSERC), grants RGPIN-2019-04190 and RGPIN-2026-06145, DGAG, Mitacs, the Canadian Statistical Sciences Institute (CANSSI), the SOA Hickman Scholar Program, the Chaire d'actuariat of Université Laval, the SCOR Foundation for Science and the Fonds de recherche du Québec.

\section*{Statement on AI use}

The authors used large language models to propose local edits to the text that the authors had written, for clarity and concision. The authors also used them to write the code that draws the figures, whose content the authors designed. The authors used them alongside traditional tools for bibliographic search. As with any search, the authors read the passage that supports the cited claim. They also used large language models to check the proofs and to assist in the formulation of some mathematical steps. The paper is the work of the authors, who take full responsibility for its content.

\bibliographystyle{plainnat}
\bibliography{___arXiv_references_v01}

\appendix

\section{Proofs for Section~\ref{sec:why-edge-cut}}
\label{sec:S-proofs-3}

\begin{proof}[Proof of Theorem~\ref{theo:ghost-law-unique}]
We first show, by iterated integration, that $\bbP^{\mathrm{do}(S)}$ is a probability measure that satisfies the axioms. We then take any $\mathbb Q$ that satisfies the axioms, show that it has the same one-step kernels as $\bbP^{\mathrm{do}(S)}$, and obtain $\mathbb Q=\bbP^{\mathrm{do}(S)}$ by~induction\linebreak along the topological order.

We show that the product \eqref{eq:edgewise-law} is a probability measure. For every~$j\in[p]$, the factor~$j$ of \eqref{eq:edgewise-law}, namely~$\kappa_j^{\mathrm{do}(S)}$ if~$j\in S$ and~$\kappa_j$ if~$j\in\overline S$, is a Markov kernel that depends only on~$\mathbf z_{[j-1]}$ because~${I_j\subseteq\pa(j)\subseteq[j-1]}$. Integrating the indicator~$\mathbf 1\{\mathbf z\in A\}$ with $A\in\mathcal B$ against the factors of \eqref{eq:edgewise-law}, from factor $p$ innermost to the parentless $\kappa_1$ outermost, thus defines a probability measure on~$\cZ$. The marginal of $\bbP^{\mathrm{do}(S)}$ on $\cZ_{[j]}$ is the product of its marginal on~$\cZ_{[j-1]}$ and the factor~$j$. The factors of \eqref{eq:edgewise-law} are thus the one-step kernels of $\bbP^{\mathrm{do}(S)}$, almost surely under~$\bbP^{\mathrm{do}(S)}$, so we can check the axioms on these factors.

We show that $\bbP^{\mathrm{do}(S)}$ satisfies the axioms. For $j\notin S$, the factor~$j$ is $\kappa_j(\cdot\mid\mathbf z_{\pa(j)})$ by~\eqref{eq:edgewise-law}, so \eqref{ax:preservation} holds. For~$j\in S$, the factor $j$ is $\kappa_j$ integrated against the kernel $\mu_j(\cdot\mid\mathbf z_{[j-1]})=\bbP_{O_j}$, so \eqref{ax:retrofitting} holds by \eqref{eq:do_kernel}. This kernel $\mu_j$ is constant in $\mathbf z_{[j-1]}$ \eqref{ax:exogeneity} and calibrated to $\cL(\mathbf Z_{O_j})$~\eqref{ax:calibration}. The first part of the proof is complete.

We show that the axioms determine the one-step kernels. Let $\mathbb Q\in\mathcal P(\cZ)$ satisfy the axioms. The spaces are standard Borel, so we can factorize $\mathbb Q$ into its one-step kernels,
$$
\mathbb Q(d\mathbf z)=\prod_{j=1}^p\mathbb Q(Z_j\in dz_j\mid\mathbf Z_{[j-1]}=\mathbf z_{[j-1]}),
$$
with iterated integration as in \eqref{eq:edgewise-law}. For $j\notin S$, Axiom~\eqref{ax:preservation} gives the one-step kernel $\kappa_j$ at the parents of $j$ for $\mathbb Q_{[j-1]}$-almost every~$\mathbf z_{[j-1]}$. For $j\in S$, \eqref{ax:retrofitting} gives the one-step kernel as~$\kappa_j$ integrated against a mixing kernel~$\mu_j$. By \eqref{ax:exogeneity}, the law~$\mu_j(\cdot\mid\mathbf z_{[j-1]})$ is the same law for every~$\mathbf z_{[j-1]}$, so it equals its expectation under~$\mathbb Q$, and \eqref{ax:calibration} gives $\mu_j=\bbP_{O_j}$. The one-step kernel is $\kappa_j^{\mathrm{do}(S)}(\cdot\mid\mathbf z_{I_j})$ from \eqref{eq:do_kernel}, at~$\mathbb Q_{[j-1]}$-almost every~$\mathbf z_{[j-1]}$. The one-step kernels of $\mathbb Q$ are thus $\mathbb Q$-a.s.\ the factors of \eqref{eq:edgewise-law}.

We show by induction on $j$, along the topological order, that the one-step kernels determine the measure. Suppose that $\mathbb Q$ and $\bbP^{\mathrm{do}(S)}$ have the same marginal on $\cZ_{[j-1]}$. Their one-step kernels at $j$ agree almost surely under this marginal, so they also have the same marginal on $\cZ_{[j]}$. Starting from their common parentless marginal $\kappa_1$ on $\cZ_1$, this step gives the same marginal on $\cZ_{[2]}$, then on $\cZ_{[3]}$, and so on up to $\cZ_{[p]}=\cZ$, thus $\mathbb Q=\bbP^{\mathrm{do}(S)}$.
\end{proof}

\section{Proofs for Section~\ref{sec:ghost-representation}}
\label{sec:S-proofs-4}

\begin{proof}[Proof of Proposition~\ref{prop:ghost-representation}]

For $j\in S$, we write $\varepsilon^\star_j:=(\tilde{\mathbf Z}^{(j)}_{O_j},\varepsilon_j)$ for the enlarged noise, and for~${j\in\overline S}$, we set~$\varepsilon^\star_j:=\varepsilon_j$. Each $\varepsilon^\star_j$ is a function of $(\tilde{\boldsymbol\varepsilon}^{(j)},\varepsilon_j)$ alone, where $\tilde{\boldsymbol\varepsilon}^{(j)}$ is empty for~${j\in\overline S}$. The pairs~$(\tilde{\boldsymbol\varepsilon}^{(j)},\varepsilon_j)_{j\in[p]}$ are mutually independent by \S\ref{sec:setup} and Definition~\ref{ass:ghost-noise}, so the noises $(\varepsilon^\star_j)_{j\in[p]}$ are mutually independent. For $j\in S$, the noise $\varepsilon^\star_j$ has law~$\bbP_{O_j}\otimes\eta_j$, because~$\tilde{\mathbf Z}^{(j)}_{O_j}$ has law~$\bbP_{O_j}$ by Definition~\ref{def:anc-ghost} and is independent of $\varepsilon_j$. At each~$j$, the vector~$\mathbf Z^{\mathrm{do}(S)}_{[j-1]}$ is a function of the previous noises $(\varepsilon^\star_k)_{k<j}$, which are independent of $\varepsilon^\star_j$. Given~$\mathbf Z^{\mathrm{do}(S)}_{[j-1]}$, the law of $Z^{\mathrm{do}(S)}_j$ is thus the law of~$h_j$ evaluated at fixed endogenous inputs and at the random noise $\varepsilon^\star_j$, namely the standardized kernel~$h_j(\mathbf z_{I_j},\cdot)_{\#}(\bbP_{O_j}\otimes\eta_j)$, i.e., $\kappa_j^{\mathrm{do}(S)}(\cdot\mid\mathbf z_{I_j})$ for~$j\in S$, by Definition~\ref{def:standardized-kernel}, and $\kappa_j(\cdot\mid\mathbf z_{\pa(j)})$ for~$j\in\overline S$. Multiplying these conditional laws along the\linebreak topological order gives \eqref{eq:edgewise-law}.
\end{proof}

\begin{proof}[Proof of Corollary~\ref{cor:bridge}]
Fix Borel sets~$A$ and~$B$, and let $C$ be the set of pairs~$(\mathbf z_S,\mathbf e)$ in~$\cZ_S\times\cE_{\overline S}$ with~${\mathbf z_S\in A}$ and~${\Psi(\mathbf z_S,\mathbf e)\in B}$, a measurable set because~$\Psi$ is jointly~measurable. \mbox{Proposition}~\ref{prop:po-exchangeability}(i)~gives
$$
\{\mathbf Z^{\mathrm{do}(S)}_S\in A,\mathbf Z^{\mathrm{do}(S)}_{\overline S}\in B\}=\{(\mathbf Z^{\mathrm{do}(S)}_S,\boldsymbol\varepsilon_{\overline S})\in C\}.
$$
By independence (Proposition~\ref{prop:Sbar-screening}i), the pair~$(\mathbf Z^{\mathrm{do}(S)}_S,\boldsymbol\varepsilon_{\overline S})$ has law~$\bbP^{\mathrm{do}(S)}_S\otimes\eta_{\overline S}$. For fixed~${\mathbf z_S\in A}$, only the noise~$\boldsymbol\varepsilon_{\overline S}$ remains random, and~$\Psi(\mathbf z_S,\boldsymbol\varepsilon_{\overline S})$ is the potential outcome~$\mathbf Z_{\overline S}(\mathbf z_S)$, whose law is the hard-intervention law of Definition~\ref{def:potential-outcomes}. The probability~$\cL\{\mathbf Z_{\overline S}\mid\mathrm{do}(\mathbf Z_S=\mathbf z_S)\}(B)$ is measurable in~$\mathbf z_S$ because~$\Psi$ is jointly measurable. Its integral over~$A$ against~$\bbP^{\mathrm{do}(S)}_S$ is the probability of~$C$ under the product law, which gives the display. By the definition of a conditional law as a disintegration, the hard-intervention laws are then a version of the conditional law of~$\mathbf Z^{\mathrm{do}(S)}_{\overline S}$ given~$\mathbf Z^{\mathrm{do}(S)}_S$, unique $\bbP^{\mathrm{do}(S)}_S$-almost everywhere because~$\cZ_{\overline S}$~is~standard~Borel. \end{proof}

\section{Proofs for Section~\ref{sec:confounding}}
\label{sec:S-proofs-5}

\begin{proof}[Proof of Proposition~\ref{theo:unconf-null}]
We first show (i)$\Leftrightarrow$(ii). Under (ii), the two laws coincide, so~${\Conf_S(\nu;a)=0}$ at every~$a$. Under (i), the functional~${\nu^{\mathbb Q}(A):=\mathbb Q(A)}$, indexed by the Borel sets~${A\in\mathcal B}$ with the power set of~$\mathcal B$ as~index space, has zero confounding bias at every~$A$, which is (ii). If (ii) holds, (i) holds automatically. We now show (ii)$\Leftrightarrow$(iii). The factors of \eqref{eq:factorize} and \eqref{eq:edgewise-law} coincide at $j\notin S$. If (iii) holds, they agree almost surely at every $j\in[p]$, and the induction in the proof of Theorem~\ref{theo:ghost-law-unique} gives (ii). Conversely, equal laws have the same one-step kernels almost surely, so under (ii) the factors agree at every $j\in S$, which is (iii).

For the conditional independence, the conditional law of $Z_j$ given $\mathbf Z_{\pa(j)}$ depends on $\mathbf Z_{I_j}$ alone under (iii). Conversely, the conditional independence makes the kernel~$\kappa_j$ equal to the conditional law of~$Z_j$ given~$\mathbf Z_{I_j}$ outside a~$\bbP_{\pa(j)}$-null set. By the absolute continuity, this set is also null for the product of the laws of~$\mathbf Z_{I_j}$ and~$\mathbf Z_{O_j}$, and integrating~$\mathbf u$ in~\eqref{eq:do_kernel} gives~(iii).
\end{proof}

\begin{remark}[Confounding bias is not monotone in nested coalitions]
\label{rem:conf-endpoints}
A coalition~$S$ that contains the parents of each of its nodes gives $\bbP^{\mathrm{do}(S)}=\bbP$ by Proposition~\ref{theo:unconf-null}, hence~${\Conf_S(\nu;a)=0}$. The coalitions $\varnothing$ and~$[p]$ are of this kind. Along a chain from $\varnothing$ to $[p]$, the absolute confounding bias is thus not monotone unless it vanishes on the whole chain. In the running example, the covariance of $Z_2$ and $Z_3$ has confounding bias~$0$, then $ca$, then $ca$, then $0$ along the coalitions~${\varnothing\subset\{2\}\subset\{2,3\}\subset[3]}$.
\end{remark}

\begin{proof}[Proof of Corollary~\ref{cor:telescoping-conf}]
(i) Because the parents in $S$ of a node of $S_r$ lie in $S_r$, the laws $\mathbb Q^{(r)}$ and $\mathbb Q^{(r-1)}$ share every factor of \eqref{eq:edgewise-law} except at $j$, where $\mathbb Q^{(r)}$ has $\kappa^{\mathrm{do}(S)}_{j}$ and $\mathbb Q^{(r-1)}$ has $\kappa_{j}$, and they coincide exactly when these factors agree almost everywhere under their common marginal on~$\cZ_{[j-1]}$. If~${\mathbb Q^{(r)}=\mathbb Q^{(r')}}$, the two factors are versions of one one-step kernel at each step from~${r'+1}$ to~$r$, and induction makes each such step null. The converse is immediate.

(ii) Suppose that~${\pa(S)\cap\de(S)=\varnothing}$. A node of~$O_{j}$ with an ancestor in~$S$ would lie in~$\pa(S)\cap\de(S)$, so no node of~$\An(O_{j})$ belongs to~$S$ and the randomization of~$S_{r-1}$ leaves the law of the outside parents of~$j$ unchanged. The block~${\mathbf Z^{\mathrm{do}(S_{r-1})}_{O_{j}}=\mathbf Z_{O_{j}}}$ is a function of~$\boldsymbol\varepsilon_{\overline S}$ and thus has law~$\bbP_{O_{j}}$ and, by Proposition~\ref{prop:Sbar-screening} for~$S_{r-1}$, it is independent of~$\mathbf Z^{\mathrm{do}(S_{r-1})}_{I_{j}}$. Intervening on~$S_r$ in the structural equations of~$\mathbf Z^{\mathrm{do}(S_{r-1})}$, where the nodes of~$S_{r-1}$, already intervened on, have no outside parent, changes only the factor at~$j$, which becomes~$\kappa_{j}$ standardized against~$\bbP_{O_{j}}$, and this gives~$\mathbb Q^{(r)}$. Under~$\mathbb Q^{(r-1)}$, the kernel~$\kappa_{j}$ is a version of the conditional law of~$Z_{j}$ given~$\mathbf Z_{\pa(j)}$ and, by the same independence and~\eqref{eq:do_kernel}, the kernel $\kappa^{\mathrm{do}(S)}_{j}$ is a version given~$\mathbf Z_{I_{j}}$, so the conditional independence is the criterion of~(i).
\end{proof}

\begin{proof}[Proof of Proposition~\ref{prop:density}]
We show that (ii) implies \eqref{eq:density} and thus~(i). Fix a node $j$ of~$S$. On~$\cZ_{\Pa(j)}$, we compare the measures
$$
\bbP^{\mathrm{do}(S)}_{\pa(j)}(d\mathbf z_{\pa(j)})\kappa_j^{\mathrm{do}(S)}(dz_j\mid\mathbf z_{I_j})
\qquad\text{and}\qquad
\bbP^{\mathrm{do}(S)}_{\pa(j)}(d\mathbf z_{\pa(j)})\kappa_j(dz_j\mid\mathbf z_{\pa(j)}).
$$
By~(ii), the first measure has a Radon--Nikodym derivative~$w_j$ with respect to the second measure. Because $\cZ_j$ is standard Borel, $w_j$ satisfies the identity defining it for $\bbP^{\mathrm{do}(S)}_{\pa(j)}$-almost every~$\mathbf z_{\pa(j)}$, so~$\kappa_j^{\mathrm{do}(S)}(dz_j\mid\mathbf z_{I_j})=w_j(z_j,\mathbf z_{\pa(j)})\kappa_j(dz_j\mid\mathbf z_{\pa(j)})$ for these $\mathbf z_{\pa(j)}$. We replace each factor $\kappa_j^{\mathrm{do}(S)}$ of~\eqref{eq:edgewise-law} by $w_j\kappa_j$, one node at a time along the topological order. At node $j$, the two factors agree almost surely under the marginal of $\bbP^{\mathrm{do}(S)}$ on $\cZ_{[j-1]}$, so the induction step in the proof of Theorem~\ref{theo:ghost-law-unique} leaves the marginal on $\cZ_{[j]}$ unchanged, and we obtain the iterated integral of the statement. By \eqref{eq:factorize}, the product of the kernels $\kappa_j$ in this integral is~$\bbP(d\mathbf z)$, which gives \eqref{eq:density}, and \eqref{eq:density} implies~(i).

We show that (i) implies (ii). Fix~$j\in S$. Under~(i), the law of~$(\mathbf Z_{\pa(j)},Z_j)$ under~$\bbP^{\mathrm{do}(S)}$ has a density with respect to its law under~$\bbP$. By~\eqref{eq:edgewise-law} and~\eqref{eq:factorize}, the conditional laws of~$Z_j$ given~$\mathbf Z_{\pa(j)}$ under the two laws are~$\kappa_j^{\mathrm{do}(S)}$ and~$\kappa_j$, and this density of the law of $(\mathbf Z_{\pa(j)},Z_j)$, divided by the corresponding density of the law of $\mathbf Z_{\pa(j)}$, gives~(ii).
\end{proof}

We recall the abstract Bayes formula of \citet{Kallianpur/Striebel:1968}, see also \citet[Proposition~B.41]{Bjork:2019}, which expresses a conditional expectation under a law $\mathbb Q \ll \bbP$ through conditional expectations under $\bbP$.

\begin{lemma}[Abstract Bayes formula]
\label{lem:abstract-bayes}
Let $\mathbb Q$ be a probability measure on $\cZ$ with Radon--Nikodym derivative $w = d\mathbb Q / d\bbP$, a measurable map from $\cZ$ to $[0,\infty)$, let $A \subseteq [p]$, and let $g$ be measurable with $g(\mathbf Z)$ integrable under $\mathbb Q$. With $\bbE$ taken under $\bbP$, the conditional expectation $\bbE\{w(\mathbf Z) \mid \mathbf Z_A\}$ is strictly positive $\mathbb Q$-almost surely, and
$$
\bbE^{\mathbb Q}\{g(\mathbf Z) \mid \mathbf Z_A\} = \frac{\bbE\{g(\mathbf Z) w(\mathbf Z) \mid \mathbf Z_A\}}{\bbE\{w(\mathbf Z) \mid \mathbf Z_A\}} \quad \text{$\mathbb Q$-almost surely.}
$$
\end{lemma}

For a proof, we refer to \citet[Appendix~B, Proposition~B.41]{Bjork:2019}, applied on $(\cZ, \mathcal B, \bbP)$ with their random variable taken as $g(\mathbf Z)$ and their sub $\sigma$-field generated by $\mathbf Z_A$. Their proof also shows that the denominator is strictly positive $\mathbb Q$-almost surely.

\begin{proof}[Proof of Proposition~\ref{prop:conf-density}]
By Lemma~\ref{lem:abstract-bayes} with~$\mathbb Q=\bbP^{\mathrm{do}(S)}$ and $w=w_S$, the statistical functional~$\nu^{\bbP^{\mathrm{do}(S)}}(\mathbf a)$ is the ratio, for $\bbP^{\mathrm{do}(S)}_A$-almost every~$\mathbf a$,
$$
\frac{\bbE\{g(\mathbf Z)w_S(\mathbf Z)\mid\mathbf Z_A=\mathbf a\}}{\bbE\{w_S(\mathbf Z)\mid\mathbf Z_A=\mathbf a\}},
$$
and subtracting it from~$\nu^{\bbP}(\mathbf a)$ gives the first claim. When $\Pa(S)\subseteq A$, the Radon--Nikodym derivative~$w_S(\mathbf Z)$ is a function of~$\mathbf Z_A$ by Proposition~\ref{prop:density}, so its conditional covariance with~$g(\mathbf Z)$ given~$\mathbf Z_A$ vanishes. Finally, by~\eqref{eq:density}, the law~$\bbP^{\mathrm{do}(S)}_A$ has, with respect to~$\bbP_A$, the density~$\bbE\{w_S(\mathbf Z)\mid\mathbf Z_A\}$ which is the denominator of the first claim. Because $w_S\geq0$, we have $w_S(\mathbf Z)=0$ $\bbP$-almost surely on the event where $\bbE\{w_S(\mathbf Z)\mid\mathbf Z_A\}=0$, so the conditional covariance vanishes there too. The confounding bias~$\Conf_S(\nu;\mathbf Z_A)$ is integrable under~$\bbP^{\mathrm{do}(S)}$ by assumption, so its average against~$\bbP^{\mathrm{do}(S)}_A$ is
$$
\bbE[\Conf_S(\nu;\mathbf Z_A)\bbE\{w_S(\mathbf Z)\mid\mathbf Z_A\}]=-\bbE[\Cov\{g(\mathbf Z),w_S(\mathbf Z)\mid\mathbf Z_A\}],
$$
which completes the proof.\end{proof}

\begin{proof}[Proof of Proposition~\ref{prop:identification}]
For $j\in S$, let $\lambda_j:=\bbP^{\mathrm{do}(S)}_{I_j}\otimes\bbP_{O_j}$, the law of the inputs of~$\kappa_j$ before we integrate out~$\mathbf Z_{O_j}$ to build~$\kappa_j^{\mathrm{do}(S)}$, and for $j\notin S$, we set~${\lambda_j:=\bbP^{\mathrm{do}(S)}_{\pa(j)}}$, which equals~$\bbP_{\pa(j)}$ when ${j\notin\De(S)}$.

Let $\mathbb Q$ be the edgewise interventional law of an SCM with the graph~$\cG$, the law~$\bbP$ and kernels~$\kappa_j'$. Both~$\kappa_j'$ and~$\kappa_j$ are versions of the conditional law of~$Z_j$ given~$\mathbf Z_{\pa(j)}$ under~$\bbP$, hence equal outside a $\bbP_{\pa(j)}$-null Borel set, which is $\lambda_j$-null under parts~(i) and~(ii) of Assumption~\ref{ass:positivity}, and the induction proving Theorem~\ref{theo:ghost-law-unique} gives~$\mathbb Q=\bbP^{\mathrm{do}(S)}$. Conversely, suppose that Assumption~\ref{ass:positivity} fails at a node $j\in\De(S)$, so that a $\bbP_{\pa(j)}$-null Borel set~$E$ has~$\lambda_j(E)>0$. A kernel~$\kappa_j'$ that differs from~$\kappa_j$ only on~$E$, where it gives a slightly larger probability to one point of~$\cZ_j$, keeps the law~$\bbP$ and the minimality of Definition~\ref{def:structural-mechanisms}(ii), but changes the factor~$j$ in~\eqref{eq:edgewise-law} on the Borel set~$E$, which $\lambda_j$ charges, hence the edgewise interventional law. At~${j\in S}$, the factor~$j$ is the integral~\eqref{eq:do_kernel} of~$\kappa_j'$ over the outside parents, so the standardized kernel~$\kappa_j^{\prime\mathrm{do}(S)}$ of~$\kappa_j'$ differs from~$\kappa_j^{\mathrm{do}(S)}$, because the probability of this point increases on~$E$ and~${\lambda_j(E)>0}$.

If~$\bbP^{\mathrm{do}(S)} \ll \bbP$, taking marginals gives part~(ii) of Assumption~\ref{ass:positivity}, and part~(i) at every node~$j\in S$ with $\lambda_j=\bbP^{\mathrm{do}(S)}_{\pa(j)}$, which Proposition~\ref{prop:Sbar-screening} gives when~$O_j\cap\de(S)=\varnothing$.
\end{proof}

\section{Calculations for the running example}
\label{sec:S-running}

We calculate the entries of Table~\ref{tab:running-example-telescope}. Because~$f$ is linear, we have
$$
\begin{aligned}
\nu_J^{\mathbb Q}(z_2,z_3)&=\beta_1\bbE^{\mathbb Q}(Z_1\mid Z_2=z_2,Z_3=z_3)+\beta_2z_2+\beta_3z_3,\\
\nu_{T,2}^{\mathbb Q}(z_2)&=\beta_1\bbE^{\mathbb Q}(Z_1\mid Z_2=z_2)+\beta_2z_2+\beta_3\bbE^{\mathbb Q}(Z_3\mid Z_2=z_2).
\end{aligned}
$$
In~$\nu_{I,2}^{\mathbb Q}$, the term~$\beta_2z_2$ of~$\nu_J^{\mathbb Q}$ integrates to zero against the difference of two laws, and
$$
\begin{aligned}
\nu_{I,2}^{\mathbb Q}(z_2,z_2')=& \beta_1\int\bbE^{\mathbb Q}(Z_1\mid Z_2=z_2,Z_3=z_3)\{d\mathbb Q(z_3\mid Z_2=z_2)-d\mathbb Q(z_3\mid Z_2=z_2')\}\\ &+\beta_3\{\bbE^{\mathbb Q}(Z_3\mid Z_2=z_2)-\bbE^{\mathbb Q}(Z_3\mid Z_2=z_2')\}.
\end{aligned}
$$
Every entry of Table~\ref{tab:running-example-telescope} thus follows from three conditional expectations under each of the three laws: those of~$Z_1$ given~$Z_2$ and given~$(Z_2,Z_3)$, and that of~$Z_3$ given~$Z_2$.

Under~$\mathbb Q^{(0)}$ the vector~$\mathbf Z$ is that of \S\ref{sec:running}. In a slight abuse of notation, used in this section only, we also write~$\mathbf Z$ for~$\mathbf Z^{\mathrm{do}(\{2\})}$ and~$\mathbf Z^{\mathrm{do}(\{2,3\})}$ of Definition~\ref{def:edgewise-ghost-law} when we calculate under their laws~$\mathbb Q^{(1)}$ and~$\mathbb Q^{(2)}$ (Proposition~\ref{prop:ghost-representation}). With the replicas~$\tilde Z_1^{(2)}$ and~$\tilde Z_1^{(3)}$ of~$Z_1$ from \S\ref{sec:example}, independent of each other and of the noises, we have~$Z_1=\varepsilon_1$ under the three laws and
$$
Z_2=
\begin{cases}
aZ_1+\varepsilon_2 & \text{under } \mathbb Q^{(0)},\\
a\tilde Z_1^{(2)}+\varepsilon_2 & \text{under } \mathbb Q^{(1)} \text{ and } \mathbb Q^{(2)},
\end{cases}
\quad
Z_3-bZ_2=
\begin{cases}
cZ_1+\varepsilon_3 & \text{under } \mathbb Q^{(0)} \text{ and } \mathbb Q^{(1)},\\
c\tilde Z_1^{(3)}+\varepsilon_3 & \text{under } \mathbb Q^{(2)}.
\end{cases}
$$
Under~$\mathbb Q^{(0)}$, the variables~$Z_2=aZ_1+\varepsilon_2$ and~$Z_3-bZ_2=cZ_1+\varepsilon_3$ are two measurements of~$Z_1$, with noises independent of each other and of~$Z_1$, so
$$
\begin{aligned}
&\Cov^{\mathbb Q^{(0)}}(Z_1,Z_2)=a, &&\Cov^{\mathbb Q^{(0)}}(Z_1,Z_3-bZ_2)=c, &&\Cov^{\mathbb Q^{(0)}}(Z_2,Z_3-bZ_2)=ac,\\
&\Var^{\mathbb Q^{(0)}}(Z_2)=\mathsf A^{-1}, &&\Var^{\mathbb Q^{(0)}}(Z_3-bZ_2)=\mathsf C^{-1},
\end{aligned}
$$
with~$\mathsf A=(1+a^2)^{-1}$ and~$\mathsf C=(1+c^2)^{-1}$ as in Table~\ref{tab:running-example-telescope}. Given~$Z_2$ alone, we observe only the first measurement, and the noise~$\varepsilon_3$ is independent of~$Z_2$, so
$$
\bbE^{\mathbb Q^{(0)}}(Z_1| Z_2=z_2)=a\mathsf Az_2,
\ \ 
\bbE^{\mathbb Q^{(0)}}(Z_3| Z_2=z_2)=bz_2+c\bbE^{\mathbb Q^{(0)}}(Z_1| Z_2=z_2)=(b+ac\mathsf A)z_2.
$$
Knowing~$(Z_2,Z_3)$ is the same as knowing the two measurements~$Z_2$ and~$Z_3-bZ_2$, because each pair is a linear function of the other. The vector~$(Z_1,Z_2,Z_3-bZ_2)$ is centered Gaussian, so the usual formula built from the moments above gives
$$
\begin{aligned}
\bbE^{\mathbb Q^{(0)}}(Z_1\mid Z_2=z_2,Z_3=z_3)
&=\begin{pmatrix} a & c\end{pmatrix}
\begin{pmatrix}\mathsf A^{-1} & ac\\ ac & \mathsf C^{-1}\end{pmatrix}^{-1}
\begin{pmatrix} z_2\\ z_3-bz_2\end{pmatrix}\\
&=\mathsf D\{az_2+c(z_3-bz_2)\}=\mathsf D\{(a-bc)z_2+cz_3\},
\end{aligned}
$$
where the determinant of the~$2\times2$ matrix is~$\mathsf A^{-1}\mathsf C^{-1}-a^2c^2=1+a^2+c^2=\mathsf D^{-1}$. Substituting these three conditional expectations gives the row~$\nu^{\mathbb Q^{(0)}}$ of the table.

Under~$\mathbb Q^{(1)}$, the variable~$Z_2$ is independent of the pair~$(Z_1,Z_3-bZ_2)$, whose law is the same as under~$\mathbb Q^{(0)}$. By independence, the conditional expectation of~$Z_1$ given~$Z_2=z_2$ is zero, that of~$Z_3$ given~$Z_2=z_2$ is~$bz_2$, and only the measurement~$Z_3-bZ_2=cZ_1+\varepsilon_3$ informs~$Z_1$, so
$$
\bbE^{\mathbb Q^{(1)}}(Z_1\mid Z_2=z_2,Z_3=z_3)
=\frac{\Cov^{\mathbb Q^{(1)}}(Z_1,Z_3-bZ_2)}{\Var^{\mathbb Q^{(1)}}(Z_3-bZ_2)}(z_3-bz_2)
=c\mathsf C(z_3-bz_2).
$$
Under~$\mathbb Q^{(2)}$, the variable~$Z_1$ is independent of the pair~$(Z_2,Z_3-bZ_2)$, so the two conditional expectations of~$Z_1$ are zero, and that of~$Z_3$ given~$Z_2=z_2$ is still~$bz_2$. Setting~$a=0$ in the row~$\nu^{\mathbb Q^{(0)}}$, also in~$\mathsf A$ and~$\mathsf D$, gives the row~$\nu^{\mathbb Q^{(1)}}$, setting also~$c=0$ gives the row~$\nu^{\mathbb Q^{(2)}}$, and the lower rows follow by difference.

\end{document}